\pdfoutput=1
\documentclass[11pt]{amsart}
\usepackage[T1]{fontenc}
\usepackage{lmodern,amsmath,amssymb,amsthm,microtype}
\usepackage[margin=1.05in]{geometry}
\usepackage[colorlinks=true,linkcolor=blue,citecolor=blue,urlcolor=blue]{hyperref}
\hypersetup{pdftitle={The number of solutions of Thue equations of large discriminant},pdfauthor={Gregory V. Chudnovsky}}
\newtheorem{theorem}{Theorem}
\newtheorem{conjecture}{Conjecture}
\newtheorem{lemma}{Lemma}[section]
\newtheorem{proposition}[lemma]{Proposition}
\newtheorem{corollary}[lemma]{Corollary}
\theoremstyle{definition}
\newtheorem{remark}[lemma]{Remark}
\numberwithin{equation}{section}
\newcommand{\Q}{\mathbb Q}
\newcommand{\Z}{\mathbb Z}
\newcommand{\R}{\mathbb R}
\newcommand{\C}{\mathbb C}

\newcommand{\fD}{\mathfrak D}
\newcommand{\cO}{\mathcal O}
\newcommand{\Cl}{\mathcal C}
\newcommand{\Hi}{\mathcal H}
\newcommand{\Ac}{\mathcal A}
\newcommand{\Ex}{\mathcal X}
\newcommand{\la}{\lambda}
\newcommand{\del}{\delta}
\newcommand{\ind}{\mathbf 1}
\newcommand{\Nm}{\mathrm N}
\newcommand{\ABC}{\textup{(ABC$_b$)}}
\begin{document}
\title[Thue equations of large discriminant]{The number of solutions of Thue equations\\ of large discriminant}
\author{Gregory V. Chudnovsky}
\thanks{Developed with AI assistance (Claude, Anthropic; GPT, OpenAI; Gemini, Google), including the derivation,
verification and exposition of the arguments.}
\date{December 13, 2026}
\begin{abstract}
Let $F$ be an irreducible binary form of degree $n\ge 4$ with integer coefficients and discriminant $D$, with $r$ real roots and $s$ pairs of non-real
roots. Let $N(F)$ count the integer solutions of $|F(x,y)|=1$ up to simultaneous change of sign. Assuming the $abc$ inequality for number fields of
bounded degree, with the factor $1+\eta$ on both the truncated counting function and the logarithmic root discriminant, we prove for $|D|$
sufficiently large in terms of $n$ that
\[
 N(F)\le 2r+s+2\quad(n\ge 23),\qquad N(F)\le 3(r+s)\quad(n\ge 4).
\]
For $n\ge 5$ and $|D|$ sufficiently large, Akhtari gives the unconditional bound $9r+4s$. For forms without real roots we prove unconditionally that
$N(F)\le s+2$ if $n=2s\ge 6$ and $|D|>(25/2)^{n(n-1)}$. In every even degree $2s\ge 4$ there are forms without real roots of arbitrarily large
discriminant with $N(F)=s+1$.
For quartics without real roots we give a uniform proof that $N(F)\le 4$. Up to sign and integral unimodular substitution, equality holds for exactly
two forms, of discriminants $117$ and $144$. Thus $N(F)\le 3$ if $|D|>144$. Nagell treated quartics whose root field has a quadratic subfield, and
also those with primitive root field when two solutions form a basis of $\mathbb{Z}^2$.
For two types of cross-ratios of solutions and roots, we bound the sum of the truncated counting function and the logarithmic root discriminant by
$(3/n)\log|D|$ and by $(2/n)\log|D|$ plus the logarithm of an absolute determinant, respectively. We count solutions on the projective line using the
largest solution assigned to each root class.
\end{abstract}
\maketitle

\section{Introduction}

\subsection{The problem}
Let $F\in\Z[x,y]$ be an irreducible binary form of degree $n\ge3$ and discriminant $D$. Let $r$ be the number of real
roots of $F(X,1)$ and $s$ the number of pairs of complex conjugate non-real roots, so $n=r+2s$. By Thue's theorem \cite{T} the
equation
\begin{equation}\label{eq:thue0}
 |F(x,y)|=1,\qquad (x,y)\in\Z^2,
\end{equation}
has finitely many solutions. We write $N(F)$ for their number, $(x,y)$ and $(-x,-y)$ being counted as one solution.

Evertse \cite{E} was the first to bound $N(F)$ in terms of $n$ only, and Bombieri and Schmidt \cite{BS} proved that
$N(F)\le Cn$ with an absolute constant $C$. For forms of large discriminant there are better bounds, by
Evertse and Gy\H{o}ry \cite{EG}, Gy\H{o}ry \cite{Gy}, and Akhtari \cite{A1,Q,A}; see \cite[pp.~2--3]{A} for the earlier estimates, among them $6n$ for $n>400$. For $|D|$ larger than
an explicit function of $n$, \cite[Theorem~1.1]{A1} gives $N(F)\le11r+4s-1$, and \cite[Theorem~1.2]{A} gives
\begin{equation}\label{eq:akhtari}
 N(F)\ \le\ 9r+4s\qquad(n\ge5).
\end{equation}
For quartic forms, \cite[Theorem~1.1]{Q} gives $N(F)\le26$, $14$, $6$ for $(r,s)=(4,0)$, $(2,1)$, $(0,2)$.
In these proofs the solutions are divided according to their size, and the largest ones, which are counted in \cite{A} by an exponential gap
principle and linear forms in logarithms, account for $4r$ of the $9r+4s$ in \eqref{eq:akhtari}.
On the other side, the forms $x^n+p\,(x-y)(2x-y)\cdots(nx-y)$ and $x^{2s}+p\,(x-y)^2(2x-y)^2\cdots(sx-y)^2$, $p$ prime, have at least $n$, respectively $s$,
solutions \cite[Introduction]{A1}; so $N(F)$ is not bounded in terms of $r$ alone, even for forms without real roots.

In this paper we count the solutions of \eqref{eq:thue0} for $|D|$ large. Under the $abc$ inequality for number fields of bounded
degree the answer is close to $2r+s$. For forms without real roots we obtain bounds close to $s$ without any hypothesis.

In a contemporaneous preprint, Goel \cite[Theorem~1.3]{G} deduces from an effective truncated Vojta inequality bounds for Thue--Mahler and Thue equations
which, for fixed degree, are subexponential in the number of allowed primes or of prime divisors of the right-hand side. The constant there depends on the degree.
Our estimates concern the right-hand side $\pm1$ and give explicit linear bounds in the signature $(r,s)$.

\subsection{The hypothesis}
For a number field $E$ put $d_E=\log|\mathrm{disc}\,E|/[E:\Q]$, and for $u\in E\setminus\{0,1\}$ put
\[
 N^{(1)}_E(u)=\frac1{[E:\Q]}\sum_w\log \Nm(w),
\]
the sum being over the primes $w$ of $E$ at which $u$ reduces to $0$, $1$ or $\infty$, that is, at which $u$ or $1-u$ is
not a unit. Let $h$ be the absolute logarithmic height. For an integer $b\ge1$ we consider the statement

\medskip\noindent\ABC\ \emph{For every $\eta>0$ there is $C(b,\eta)$ such that for every number field $E$ with $[E:\Q]\le b$ and
every $u\in E\setminus\{0,1\}$,}
\[
 h(u)\ \le\ (1+\eta)\bigl(N^{(1)}_E(u)+d_E\bigr)+C(b,\eta).
\]

\smallskip
This uniform version of the number field $abc$ conjecture follows from Vojta's conjecture for algebraic points of bounded degree (see also \cite{V}).
It follows directly from the formal statement \texttt{sharp\_higher\_abc} of \cite{SH}. Take the base field $\Q$, the triple $(u,1-u,-1)$ and the auxiliary exponent $1$.
The exceptional polynomial and the base-field factor are both $1$. The ratios generate $\Q(u)$, of degree at most $b$.
The radical is $N^{(1)}_E(u)$, the height dominates $h(u)$, and the ramification term $[E:\Q]^{-1}\sum_w(e_w-1)\log\Nm(w)$ is at most $d_E$.
Sutherland \cite{Su} reports that the formal solution of this statement passes all the checks described there.
We take \ABC\ as a hypothesis. The coefficient $1+\eta$ on $d_E$ matters for our numerical conclusions.

\subsection{Results under \texorpdfstring{\textup{(ABC$_b$)}}{(ABC-b)}}
\begin{theorem}\label{thm:abc}
Let $n\ge4$ and assume \ABC\ for $b=n(n-1)(n-2)$. There is $D_0(n)$ such that for every irreducible binary form
$F\in\Z[x,y]$ of degree $n$ with $|D|>D_0(n)$:
\begin{itemize}
\item[\textup{(a)}] $N(F)\le2r+s+2$ if $n\ge23$;
\item[\textup{(b)}] $N(F)\le3(r+s)$.
\end{itemize}
\end{theorem}

For quartic forms \textup{(b)} reads $N(F)\le12$ and $9$ for $(r,s)=(4,0)$ and $(2,1)$. The number $D_0(n)$ depends on $n$ and on the constants
$C(b,\eta)$ for finitely many values of $\eta$.

\subsection{Unconditional results for forms without real roots}
\begin{theorem}\label{thm:complex}
Let $F\in\Z[x,y]$ be an irreducible binary form of even degree $n=2s\ge4$ without real roots.
\begin{itemize}
\item[\textup{(a)}] If $n=4$, then $N(F)\le4$. Equality holds if and only if $F$ or $-F$ is equivalent to one of the two forms
\[
 \Phi_\epsilon=x^4+\epsilon\,x^3y-x^2y^2-\epsilon\,xy^3+y^4,\qquad\epsilon\in\{0,1\},
\]
of discriminants $144$ and $117$. In particular $N(F)\le3$ if $|D|>144$.
\item[\textup{(b)}] If $n\ge6$ and $|D|>(25/2)^{n(n-1)}$, then $N(F)\le s+2$.
\end{itemize}
\end{theorem}

For forms without real roots \cite{A1} gives $4s-1$, and \cite{Q} gives $6$ for $n=4$, for $|D|$ large. Part \textup{(a)} has no condition on $D$. Under the hypotheses of \textup{(b)} we show more precisely that
$N(F)\le s+1$ unless the roots of $F$ are strongly clustered (Corollary~\ref{cor:sharpcond}).

For quartics whose root field has a quadratic subfield, part \textup{(a)} is due to Nagell \cite[Th\'eor\`emes~1 and~10]{N}, with the same two forms up to equivalence.
He counts opposite solutions separately, so his bound is $8$. He also classifies the forms in this case with exactly three solutions up to sign.

When the root field is primitive (has no quadratic subfield), Nagell \cite[Th\'eor\`eme~12, p.~393]{N2} proves $N(F)\le3$ for forms equivalent, up to sign,
to $x^4-px^3y+qx^2y^2-rxy^3+y^4$. This condition is equivalent to the existence of two solutions forming a basis of $\Z^2$.
Indeed, taking them as columns of a unimodular substitution gives the two outer coefficients $1$ after a possible change of sign.
A root of the resulting monic polynomial is a unit, as required in Nagell's theorem.
Nagell also points out a gap in the earlier unpublished argument of af~Ekenstam \cite[p.~360]{N2}.
The proof in Section~\ref{sec:quartic} treats all cases together and uses the root field only through Minkowski's discriminant bound.

\begin{theorem}\label{thm:quad}
Let $F\in\Z[x,y]$ be an irreducible binary form of degree $n=2s$ whose root field $\Q(\alpha)$, $F(\alpha,1)=0$, contains an imaginary quadratic
field $L$. Then $N(F)\le s+1$ if $s\ge3$, and $N(F)\le s$ if $s\ge2$ and $L$ is neither $\Q(\sqrt{-1})$ nor $\Q(\sqrt{-3})$. There is no condition on $D$.
\end{theorem}

For $s=2$ and $s=3$ the bound $N(F)\le s$ of Theorem~\ref{thm:quad} is due to Nagell \cite[Th\'eor\`emes~5,~8 and~15]{N}, who remarks in no.~22 of that paper that the argument extends to higher degrees;
it is the first step of the proof in Section~\ref{sec:examples}. The bound $s+1$ concerns the two fields with more units. For $s=2$ and these two fields the answer is contained in Theorem~\ref{thm:complex}\textup{(a)}.

Both bounds are attained for arbitrarily large $|D|$:

\begin{proposition}\label{prop:example}
For $s\ge2$ and an integer $T\ge1$ let $G_T(x,y)=\prod_{j=1}^s(x-jTy)$ and $F_T=G_T^2+y^{2s}$. Then $F_T$ is irreducible, has no real roots, its root field
contains $\sqrt{-1}$, $|D(F_T)|\to\infty$ as $T\to\infty$, and $N(F_T)=s+1$.
\end{proposition}

\begin{proposition}\label{prop:example2}
Let $L$ be an imaginary quadratic field other than $\Q(\sqrt{-1})$ and $\Q(\sqrt{-3})$, and let $s\ge2$. There are irreducible forms $F\in\Z[x,y]$ of degree $2s$ whose root field contains $L$,
with $|D|$ arbitrarily large and $N(F)=s$.
\end{proposition}

For $s=2$ the identity $F_T(Tx+y,x)=x^4+T^2x^2y^2-2Txy^3+y^4$ identifies the forms in Proposition~\ref{prop:example} with Nagell's first family for six representations \cite[Th\'eor\`eme~10]{N}.
So in Theorem~\ref{thm:complex}\textup{(a)} the bound $3$ for $|D|>144$ is best possible, and in Theorem~\ref{thm:complex}\textup{(b)}
one solution separates the bound from the examples.

\subsection{The arithmetic input}
Let $F(x,y)=\prod_i(x-\alpha_iy)\in\Z[x,y]$ be irreducible, and write $L_i(P)=x-\alpha_iy$ for $P=(x,y)$. For a solution $Q$ of \eqref{eq:thue0} and three roots, and for two
solutions $P,Q$ and two roots, put
\begin{equation}\label{eq:u}
 u_{abc}(Q)=-\frac{(\alpha_b-\alpha_c)\,L_a(Q)}{(\alpha_c-\alpha_a)\,L_b(Q)},\qquad
 u_{ab}(P,Q)=\frac{L_a(P)\,L_b(Q)}{L_b(P)\,L_a(Q)} .
\end{equation}
These are cross-ratios of one solution and three roots, and of two solutions and two roots; the indices $a,b,c$ of roots are not related to the degree bound $b$ in \ABC. The following holds without any hypothesis.

\begin{theorem}\label{thm:cond}
Let $F\in\Z[x,y]$ be irreducible of degree $n$ with $F(1,0)=1$.
\begin{itemize}
\item[\textup{(a)}] For a solution $Q$ of \eqref{eq:thue0} and distinct $a,b,c$, in $E=\Q(\alpha_a,\alpha_b,\alpha_c)$,
\[
 N^{(1)}_E\bigl(u_{abc}(Q)\bigr)+d_E\ \le\ \frac3n\log|D| .
\]
\item[\textup{(b)}] For two solutions $P,Q$ of \eqref{eq:thue0} with $\Delta=|\det(P,Q)|\ne0$ and $a\ne b$, in $E=\Q(\alpha_a,\alpha_b)$,
\[
 N^{(1)}_E\bigl(u_{ab}(P,Q)\bigr)+d_E\ \le\ \frac2n\log|D|+\log\Delta .
\]
\end{itemize}
\end{theorem}

The trivial estimate in \textup{(a)} is $\log\mathrm{rad}|D|+\frac3n\log|D|$. In Theorem~\ref{thm:cond} the primes at which the cross-ratio
degenerates and the ramification of $E$ are paid for by the same factors of the discriminant, and in \textup{(a)} there is equality when $D$ is squarefree.
With \ABC, part \textup{(a)} bounds every solution, and part \textup{(b)} bounds the smaller of two solutions which approximate the same root.

\subsection{The method}
We normalise $F$ to be monic of least Mahler measure $M$ in its class, and measure the distance from a solution $P=(x,y)$ to a root $\alpha_i$ on the projective line, by
$\la_i(P)=|x-\alpha_iy|/(\max(1,|\alpha_i|)\max(|x|,|y|))$. Each solution is \emph{assigned} to a root nearest to it. For each root there is also the \emph{list} of the solutions
with $\max(|x|,|y|)^2\la_i(P)<\frac12$; a solution may belong to several lists.

The starting point is the counting argument of Bombieri and Schmidt \cite{BS}, in the form given to it by Evertse and Gy\H{o}ry
\cite[Lemmas~6 and~7]{EG} and Akhtari \cite[Section~4]{A}: for a solution $P$, minimality of $M$ forces the product over all $n$ roots of certain factors $b_i(P)$ to be at
least $M(2/5)^n$, and along a list each factor is at most the ratio of the sizes of consecutive members. We use three additions to it.
\begin{itemize}
\item[(1)] The factor $b_i(P)$ is also bounded by the ratio to any larger solution lying in the list of a root which is at least as close to $P$ (Lemma~\ref{lem:step}). So the last member
of a list can be compared with the largest solution assigned to its own nearest root, and the count is expressed by these assigned maxima (Proposition~\ref{prop:count}).
\item[(2)] If two solutions are assigned to the same root, the smaller one is controlled by the configuration of all the roots, also when the roots are clustered
(Section~\ref{sec:two}).
\item[(3)] For a non-real root the largest assigned solution is bounded directly, using the projective distance between the root and its conjugate (Lemma~\ref{lem:nonreal}).
For a real root this is replaced by \ABC\ and Theorem~\ref{thm:cond}.
\end{itemize}
Working on the projective line has the effect that the solution $(1,0)$ is counted with the others.

\subsection{A conjecture, and complements}
\begin{conjecture}\label{conj}
For every $n\ge4$ there is $D_1(n)$ such that $N(F)\le2r+s+1$ for every irreducible binary form $F\in\Z[x,y]$ of degree $n$ with $|D|>D_1(n)$.
\end{conjecture}
By Proposition~\ref{prop:example} the constant $1$ cannot be lowered when $r=0$. The conjecture holds for quartic forms without real roots by
Theorem~\ref{thm:complex}\textup{(a)}, and for forms of degree at least $6$ whose root field contains an imaginary quadratic field by Theorem~\ref{thm:quad}. Under \ABC, Theorem~\ref{thm:abc}\textup{(a)}
gives $2r+s+2$ for $n\ge23$.

Section~\ref{sec:complements} contains two complements in the affine setting: at most one solution with $1\le y<\frac16|D|^{1/(2(n-1)^2)}$ approximates a given root
(Proposition~\ref{prop:small}, unconditional), and forms whose roots are pairwise at distance at least $1$ have $N(F)\le2r+1$ under \ABC, for $n\ge5$ (Theorem~\ref{thm:sep}).
Cubic forms are not considered in this paper.

Section~\ref{sec:quartic}, on quartic forms without real roots, is independent of the rest and uses only Minkowski's bound for the discriminant.

\section{Normalisation and projective distances}\label{sec:geometry}

\subsection{Normalisation}
Two forms are equivalent if one is obtained from the other by a substitution in $\mathrm{GL}_2(\Z)$. Equivalent forms have
the same $|D|$, $r$, $s$, $N$ and the same root field, and so do $F$ and $-F$. Assume that \eqref{eq:thue0} has a solution. It is primitive, so a
substitution with this solution as first column transforms $F$ into a form with value $\pm1$ at $(1,0)$. Among the forms $G$ equivalent to
$F$ or to $-F$ with $G(1,0)=1$ there is one of smallest Mahler measure, because there are finitely many monic polynomials in $\Z[X]$ of degree $n$ and bounded Mahler measure.
We call such a form \emph{minimal}. Theorems~\ref{thm:abc} and~\ref{thm:complex} need only be proved for minimal forms. So in
Sections~\ref{sec:geometry}--\ref{sec:small-degree}, unless stated otherwise,
\[
 F(x,y)=\prod_{i=1}^n(x-\alpha_iy)\in\Z[x,y]\ \text{ is irreducible and minimal},\qquad f(X)=F(X,1).
\]
We put
\[
 A_i=\max(1,|\alpha_i|),\qquad M=\prod_iA_i,\qquad H=\log M,\qquad d=\log|D|,\qquad B=H-n\log\tfrac52,
\]
and for $i\ne j$
\[
 \del_{ij}=\frac{|\alpha_i-\alpha_j|}{A_iA_j}\le2,\qquad \ell_{ij}=\log\frac2{\del_{ij}}\ge0,\qquad T_i=\sum_{j\ne i}\ell_{ij},\qquad E=\sum_{i<j}\ell_{ij} .
\]
Multiplying the differences of the roots gives
\begin{equation}\label{eq:E}
 E=(n-1)H+\binom n2\log2-\frac d2,\qquad \sum_iT_i=2E,\qquad T_i\le E .
\end{equation}
Since $E\ge0$, we have $d\le2(n-1)H+n(n-1)\log2$, a weak form of Mahler's inequality \cite{Ma}; so for fixed $n$, $H\to\infty$ as $|D|\to\infty$. We write $\bar\imath$ for the index of
$\bar\alpha_i$; then $T_{\bar\imath}=T_i$ and $\ell_{\bar\imath\bar\jmath}=\ell_{ij}$.

In Sections~\ref{sec:geometry}--\ref{sec:small-degree}, except Section~\ref{sec:cond}, we assume
\begin{equation}\label{eq:Dlarge}
 |D|>(25/2)^{n(n-1)} .
\end{equation}
By \eqref{eq:E}, $E-(n-1)B=\frac12\bigl(n(n-1)\log\frac{25}2-d\bigr)$, so \eqref{eq:Dlarge} and $E\ge0$ give
\begin{equation}\label{eq:B}
 B>0,\qquad E<(n-1)B .
\end{equation}

\subsection{Solutions and distances}
Let $S$ be a set of representatives of the solutions of \eqref{eq:thue0} modulo sign; it contains $(1,0)$ or $(-1,0)$, and $N(F)=|S|$. For $P=(x,y)\in S$ put
\[
 R_P=\max(|x|,|y|),\qquad t_P=\log R_P\ge0,\qquad L_i(P)=x-\alpha_iy,\qquad \la_i(P)=\frac{|L_i(P)|}{A_iR_P} .
\]
Since $\prod_i|L_i(P)|=1$,
\begin{equation}\label{eq:prod}
 \prod_{i=1}^n\la_i(P)=\exp(-H-nt_P) .
\end{equation}
For distinct $P,Q\in S$ let $\Delta=|\det(P,Q)|\ge1$. Then, for all $i\ne j$,
\begin{equation}\label{eq:tri}
 \del_{ij}\le\la_i(P)+\la_j(P),\qquad \frac{\Delta}{R_PR_Q}\le\la_i(P)+\la_i(Q) .
\end{equation}
Indeed, for vectors $v,w,z\in\C^2$ one has $\det(v,z)\,w=\det(w,z)\,v+\det(v,w)\,z$. If all three have sup-norm $1$, taking a coordinate $k$ with $|w_k|=1$ gives
$|\det(v,z)|\le|\det(w,z)|+|\det(v,w)|$. Apply this to the normalised vectors of $(\alpha_i,1)$, $P$, $(\alpha_j,1)$, and of $P$, $(\alpha_i,1)$, $Q$.

\section{Lists, and the basic count}\label{sec:lists}

\subsection{Classes and assignment}
A \emph{class} is a real root or a pair of complex conjugate roots. Let $\Cl$ be the set of classes, $K=r+s$ their number, and $m_c\in\{1,2\}$ the number of roots in the class $c$.
For $P\in S$ and conjugate roots, $\la_{\bar\imath}(P)=\la_i(P)$. We assign each $P\in S$ once and for all to a class $c(P)$ containing a root $i$ with $\la_i(P)$ minimal; such a root is
called a \emph{nearest root} of $P$. Two points assigned to the same class have a common nearest root. If $i$ is a nearest root of $P$, then by \eqref{eq:tri}, $\la_j(P)\ge\del_{ij}/2$ for $j\ne i$,
and \eqref{eq:prod} gives
\begin{equation}\label{eq:local}
 \la_i(P)\ \le\ \exp(T_i-H-nt_P) .
\end{equation}

\subsection{Lists}
For $U\subset S$ and a root $i$ let
\[
 U_i=\bigl\{P\in U:\ R_P^2\,\la_i(P)<\tfrac12\bigr\},
\]
the \emph{list} of $i$ in $U$. By the second inequality in \eqref{eq:tri}, two distinct members of a list have different $R_P$; we order the list by increasing $R_P$. The lists of conjugate roots coincide.

For $P\in S$ choose $P'\in\Z^2$ with $\det(P,P')=1$ such that, for a coordinate $k$ with $|P_k|=R_P$, $|P'_k|\le R_P/2$. Put
\[
 \beta_i(P)=-\frac{L_i(P')}{L_i(P)},\qquad b_i(P)=\frac25\max\bigl(1,|\beta_i(P)|\bigr) .
\]
The form $F(uP+wP')=F(P)\prod_i(u-\beta_i(P)w)$ is equivalent to $F$ and has value $\pm1$ at $(1,0)$, so by minimality $\prod_i\max(1,|\beta_i(P)|)\ge M$. Subtracting from $P'$ the multiple
of $P$ which annihilates the coordinate $k$ leaves a vector whose other coordinate is $\pm1/R_P$. Hence
\begin{equation}\label{eq:beta}
 \prod_{i=1}^nb_i(P)\ \ge\ e^B,\qquad |\beta_i(P)|\ \le\ \frac12+\frac1{R_P^2\,\la_i(P)} .
\end{equation}
Consequently $b_i(P)\le1$ if $R_P^2\la_i(P)\ge\frac12$, and
\begin{equation}\label{eq:binlist}
 b_i(P)\ \le\ \frac1{2R_P^2\,\la_i(P)}\qquad\text{if }R_P^2\,\la_i(P)<\tfrac12 .
\end{equation}
Since $B>0$, some $b_i(P)$ exceeds $1$. So every $P\in U$ belongs to the list $U_i$ of each of its nearest roots.

\begin{lemma}[A step, possibly with a change of root]\label{lem:step}
Let $P\ne Q$ be in $S$ with $R_Q\ge R_P$, and let $i,j$ be roots, possibly equal, with $\la_j(P)\le\la_i(P)$ and $R_Q^2\,\la_j(Q)<\frac12$. Then $b_i(P)\le R_Q/R_P$.
\end{lemma}
\begin{proof}
By \eqref{eq:tri},
\[
 R_PR_Q\,\la_i(P)\ \ge\ R_PR_Q\,\la_j(P)\ \ge\ \Delta-R_PR_Q\,\la_j(Q)\ >\ 1-\frac{R_P}{2R_Q}\ \ge\ \frac12 .
\]
So $1/(R_P^2\la_i(P))<2a$ with $a=R_Q/R_P\ge1$, and by
\eqref{eq:beta}, $b_i(P)\le\frac25\max(1,\frac12+2a)\le a$.
\end{proof}

With $j=i$ the lemma compares a member of the list of $i$ with the next one. This is the argument of \cite{BS}, \cite[Lemmas~6 and~7]{EG} and \cite[Section~4]{A}.
With $j$ a nearest root of $P$, the point $Q$ may be any larger point assigned to the class of $j$, even if $Q$ is not in the list of $i$.

\begin{proposition}[Basic count]\label{prop:ordinary}
Let $U\subset S$, and let $v_i=\max\{t_P:P\in U_i\}$, with $v_i=0$ if $U_i$ is empty. Then
\begin{equation}\label{eq:ordinary}
 \bigl(|U|-K\bigr)\,B\ \le\ \sum_{i=1}^nv_i .
\end{equation}
\end{proposition}
\begin{proof}
Remove from $U$ the last member of each non-empty list. There are at most $K$ distinct lists, so at most $K$ points are removed; let $X$ be the rest. For $P\in X$ and a root $i$ with
$P\in U_i$, Lemma~\ref{lem:step} bounds $b_i(P)$ by the ratio of $R$ at the next member of $U_i$ and at $P$; for the other roots $b_i(P)\le1$. For a fixed $i$ these ratios are greater than $1$ and
their product over the whole list is at most $e^{v_i}$. Multiply the first inequality of \eqref{eq:beta} over $P\in X$.
\end{proof}
The sum in \eqref{eq:ordinary} runs over all $n$ roots; both roots of a conjugate pair are kept, although their lists coincide.

\subsection{Non-real roots}
\begin{lemma}\label{lem:nonreal}
Let $Q\in S$ be assigned to a non-real class, and let $i$ be a root of this class. Then
\begin{equation}\label{eq:Vcomplex}
 nt_Q+H\ \le\ T_i+\ell_{i\bar\imath}\ \le\ 2T_i\ \le\ 2E ,
\end{equation}
and in particular $t_Q<2B$. If $Q'\in S$ is assigned to a different non-real class, then $t_Q+t_{Q'}<(2-\frac4n)B$.
\end{lemma}
\begin{proof}
By \eqref{eq:tri}, $\del_{i\bar\imath}\le\la_i(Q)+\la_{\bar\imath}(Q)=2\la_i(Q)$, and \eqref{eq:local} gives the first inequality; the others are clear, and $nt_Q\le2E<2nB$ by \eqref{eq:B}.
Let $j$ be a root of the class of $Q'$. The four roots $i,\bar\imath,j,\bar\jmath$ are distinct, so $2(T_i+T_j)\le\sum_kT_k=2E$ and $\ell_{i\bar\imath}+\ell_{j\bar\jmath}\le E$. Adding
\eqref{eq:Vcomplex} for $Q$ and $Q'$ gives $n(t_Q+t_{Q'})+2H\le2E<2(n-1)B$, and $H\ge B$.
\end{proof}

\section{Counting by assigned maxima}\label{sec:count}

Let $S'\subset S$. For a class $c$ let $V_c$ be the maximum of $t_P$ over the points $P\in S'$ assigned to $c$, with $V_c=0$ if there is none; in that case we call $c$
\emph{unoccupied}. Let $I$ be the number of unoccupied classes, and put
\[
 \sigma=\frac2n,\qquad \tau=\frac{(1-\sigma)B}2 .
\]

\begin{proposition}\label{prop:count}
Let $n\ge4$. Suppose that every class $c$ with $V_c>\tau$ is non-real, and that in each such class exactly one assigned point of $S'$ has $t_P>\tau$, while every other
assigned point has $2t_P\le V_c-B/n$. Then
\begin{equation}\label{eq:countbound}
 \bigl(|S'|-K\bigr)B\ \le\ \sum_{c\in\Cl}m_cV_c-\sigma B\,I .
\end{equation}
\end{proposition}
\begin{proof}
Call the classes with $V_c>\tau$ \emph{high}, and let $\Hi$ be their set. Put $U=\{P\in S':t_P\le\tau\}$, so that $|S'|=|U|+|\Hi|$. Let $w_c$ be the maximum of $t_P$ over the points of $U$ assigned to $c$
(zero if there is none). Then $w_c\le\tau$, and $w_c=V_c$ for $c\notin\Hi$.

The lists $U_i$ depend only on the class of $i$. Let $\Ac$ be the set of classes whose list in $U$ is not empty, and for $i\in\Ac$ let $f(i)$ be the class to which the last member of this list is assigned. Put
\[
 d_c=\#\{i\in\Ac:\ f(i)=c\},\qquad \Ex=\{c\in\Hi:\ d_c=1\} .
\]
Every point of $U$ assigned to $i$ belongs to the list of $i$, so $w_i\le w_{f(i)}$ for $i\in\Ac$, and $w_i=0$ for $i\notin\Ac$.

For each class $c$ with $d_c>0$ and $c\notin\Ex$ remove from $U$ the largest point of $U$ assigned to $c$; it exists because $d_c>0$. Let $X$ be the set of the remaining points.
Consider a list $U_i$, $i\in\Ac$, with last member $P$ and $f(i)=c$. For a member of $X\cap U_i$ other than $P$, Lemma~\ref{lem:step} with $j=i$ bounds $b_i$ by the ratio to the next member of $U_i$. If $P\in X$,
we take one more step:
\begin{itemize}
\item if $c\notin\Ex$, to the removed point assigned to $c$. It is larger than $P$, because both lie in the list of a common nearest root and $P$ was not removed;
\item if $c\in\Ex$, to the unique point of $S'\setminus U$ assigned to $c$.
\end{itemize}
In both cases Lemma~\ref{lem:step} applies with $j$ a common nearest root in $c$. All the ratios are at least $1$ and they telescope. So for each root of the class $i$ the product of $b_i$ over $X$ is at most
$\exp(w_c)$ in the first case and $\exp(V_c)$ in the second; the same holds if $P$ was removed. For roots with empty list the product is at most $1$. Multiplying \eqref{eq:beta} over $X$, and using $d_c=1$ for $c\in\Ex$,
\begin{align*}
 |X|\,B&\le\sum_{i\in\Ac}m_i\,w_{f(i)}+2\sum_{c\in\Ex}(V_c-w_c)\\
 &\le2\sum_cd_cw_c-\sum_{i\ \mathrm{real}}V_i+2\sum_{c\in\Ex}(V_c-w_c) .
\end{align*}
For the second line: a real class has $m_i=1$, it is not high, and $w_{f(i)}\ge w_i=V_i$; real classes outside $\Ac$ have $V_i=0$.

Now $|S'|=|X|+\#\{c:d_c>0,\ c\notin\Ex\}+|\Hi|$. So $|S'|B+\sum_{i\ \mathrm{real}}V_i\le\sum_cC_c$ with
\[
 C_c=B\,\ind_{c\in\Hi}+B\,\ind_{\{d_c>0,\ c\notin\Ex\}}+2d_cw_c+2\,\ind_{c\in\Ex}(V_c-w_c) .
\]
We claim that
\begin{equation}\label{eq:slack}
 C_c\ \le\ d_cB+2V_c-\sigma B\,(d_c-1)-\sigma B\,\ind_{\{c\ \mathrm{unoccupied}\}} .
\end{equation}
\emph{$d_c=0$.} If $c$ is unoccupied, both sides are $0$. If $c$ is occupied and not high, $C_c=0$ and the right side is $2V_c+\sigma B$. If $c$ is high, $C_c=B=2\tau+\sigma B<2V_c+\sigma B$.

\emph{$d_c=1$.} Then $c$ is occupied, and $C_c=B+2V_c$ whether $c$ is high or not.

\emph{$d_c\ge2$, $c$ not high.} Here $w_c=V_c\le\tau$, and $d_cB+2V_c-C_c=(d_c-1)(B-2V_c)\ge(d_c-1)\sigma B$.

\emph{$d_c\ge2$, $c$ high.} Here $C_c=2B+2d_cw_c$ and
\[
 d_cB+2V_c-C_c=(d_c-2)(B-2w_c)+2(V_c-2w_c)\ \ge\ (d_c-2)\sigma B+\sigma B,
\]
by $w_c\le\tau$ and the hypothesis $2w_c\le V_c-B/n$.

Finally $\sum_c\bigl(d_c-\sigma(d_c-1)\bigr)=(1-\sigma)|\Ac|+\sigma K\le K$. Summing \eqref{eq:slack} over $c$ and moving $\sum_{i\ \mathrm{real}}V_i$ to the right gives \eqref{eq:countbound}.
\end{proof}

The term $-\sigma BI$ will pay for unoccupied classes when an upper bound for $V_c$ with a negative constant term is summed over all classes.

\section{Two points assigned to one class}\label{sec:two}
Let $P\ne Q$ be points of $S$ assigned to the same class, with a common nearest root $i$ and $t=t_P\le t_Q=V$. Put $U_0=t+V$,
\[
 z_j=\max\bigl(0,-\log(2\la_j(P))\bigr),\qquad Z=\sum_jz_j,\qquad E_0=\sum_{j<k}\min(z_j,z_k) .
\]
Then
\begin{equation}\label{eq:massz}
 Z\ \ge\ nt+H-n\log2\ \ge\ nt+B,\qquad 0\le z_j\le z_i<U_0,\qquad \ell_{jk}\ \ge\ \min(z_j,z_k) .
\end{equation}
The first assertion follows from \eqref{eq:prod}. For the second, $Q$ is in the list of $i$, so $\la_i(Q)<1/(2R_Q^2)$, and \eqref{eq:tri} gives $\la_i(P)>1/(2R_PR_Q)$; the other $\la_j(P)$ are
not smaller. The third follows from the first inequality in \eqref{eq:tri}. In particular $U_0>0$ and $E_0\le E$.

Since $\min(z_j,z_k)\ge z_jz_k/U_0$ and $\sum_jz_j^2\le U_0Z$, for every real $a>0$
\begin{equation}\label{eq:tangent}
 E_0\ \ge\ \frac{Z^2}{2U_0}-\frac Z2\ \ge\ \Bigl(a-\frac12\Bigr)Z-\frac{a^2}2\,U_0 .
\end{equation}

Let $z_{(1)}\ge z_{(2)}\ge\dots\ge z_{(n)}$ be the $z_j$ in decreasing order. Then $E_0=\sum_j(j-1)z_{(j)}$, and for every integer $1\le k<n$
\begin{equation}\label{eq:ordered}
 E_0\ \ge\ kZ-\binom{k+1}2\,U_0 ,
\end{equation}
because $E_0-kZ=\sum_j(j-1-k)z_{(j)}$, where only the first $k$ coefficients are negative, and $z_{(j)}<U_0$.

\begin{lemma}\label{lem:two}
Let $n\ge20$, and let $P\ne Q$ be assigned to the same non-real class, with $t=t_P\le t_Q=V$. Then $t<\tau$. If moreover $V>\tau$, then $2t\le V-B/n$.
\end{lemma}
\begin{proof}
Let $i$ be a root of the common non-real class. Then $z_i=z_{\bar\imath}$ is the largest of the $z_j$. In the sum $T_i+\ell_{i\bar\imath}=\sum_{j\ne i}\ell_{ij}+\ell_{i\bar\imath}$ replace each $\ell_{jk}$ by $\min(z_j,z_k)$:
the result is $\sum_{j\ne i}z_j+z_{\bar\imath}=Z$. Each difference $\ell_{jk}-\min(z_j,z_k)\ge0$ occurs at most twice. With \eqref{eq:Vcomplex} for $Q$ and $H\ge B$,
\[
 nV+B\ \le\ T_i+\ell_{i\bar\imath}\ \le\ Z+2(E-E_0) .
\]
By \eqref{eq:tangent} with $a=7$, then \eqref{eq:massz}, and $n-49\ge-29$,
\begin{equation}\label{eq:strong}
 2E\ \ge\ 12Z-49(t+V)+nV+B\ \ge\ (12n-49)\,t-29V+13B .
\end{equation}
Recall that $V<2B$ and $\tau=(\frac12-\frac1n)B$. If $t\ge\tau$, then
\[
 \frac{2E}B\ >\ (12n-49)\Bigl(\frac12-\frac1n\Bigr)-45\ =\ 2(n-1)+4n-\frac{159}2+\frac{49}n\ >\ 2(n-1),
\]
which contradicts \eqref{eq:B}. If $V>\tau$ and $2t>V-B/n$, then $t>(\frac14-\frac1n)B$ and $V<2t+B/n$, so by \eqref{eq:strong}
\[
 \frac{2E}B\ >\ (12n-107)\Bigl(\frac14-\frac1n\Bigr)+13-\frac{29}n\ =\ 2(n-1)+n-\frac{95}4+\frac{78}n\ >\ 2(n-1),
\]
again a contradiction; the excess $n-\frac{95}4+\frac{78}n$ is $\frac3{20}$ at $n=20$ and increases with $n$.
\end{proof}

\section{Forms without real roots of degree at least \texorpdfstring{$6$}{6}}\label{sec:complex}

In this section $r=0$ and $n=2s\ge6$. The classes are the $s$ pairs of conjugate roots, $K=s$ and $S'=S$; $V_c$ and $I$ are as in Section~\ref{sec:count}. Put
\[
 \rho=\frac{n-2}{2(n-4)}\,B,\qquad\text{so that}\qquad\Bigl(2-\frac8n\Bigr)\rho=(1-\sigma)B\quad\text{and}\quad\rho>\frac B2 .
\]

\begin{lemma}\label{lem:twop}
Let $P\ne Q$ be assigned to the same pair, with $t=t_P\le t_Q=V$. Then $t<\rho$. If moreover $V>\rho$, then
\begin{equation}\label{eq:second}
 (2n-4)\,t\ \le\ nV-B .
\end{equation}
\end{lemma}
\begin{proof}
As at the beginning of the proof of Lemma~\ref{lem:two}, where $n\ge20$ is not used, $nV+B\le Z+2(E-E_0)$. With \eqref{eq:ordered} and $Z\ge nt+B$, for every integer $1\le k<n$,
\begin{equation}\label{eq:discrete}
 2E\ \ge\ \bigl((2k-1)n-k(k+1)\bigr)\,t+\bigl(n-k(k+1)\bigr)V+2kB .
\end{equation}
For $k=2$, since $n\ge6$ and $V\ge t$, this gives $2E\ge(4n-12)t+4B$. If $t\ge\rho$, the right-hand side is at least $2(n-1)B+\frac{4(n-3)}{n-4}B$, which contradicts \eqref{eq:B}.

Suppose $V>\rho$ and $(2n-4)t>nV-B$. If $n=6$, then $\rho=B$, $t>\frac58B$, and $2E\ge12t+4B>10B$, a contradiction. If $n\ge8$, take $k=4$ in \eqref{eq:discrete} and insert $t>(nV-B)/(2n-4)$.
The coefficient of $V$ becomes $(9n^2-64n+80)/(2n-4)>0$, and at $V=\rho$ the resulting expression equals
\[
 2(n-1)B+\frac{n^2(n-8)}{4(n-4)(n-2)}\,B .
\]
Since $V>\rho$, we get $2E>2(n-1)B$, a contradiction.
\end{proof}

For two different pairs $i,c$ let $\Gamma_{ic}$ be the sum of the four numbers $\ell_{jl}$ with $j$ in $i$ and $l$ in $c$, and let $\Gamma$ be the sum of the $\Gamma_{ic}$ over the unordered pairs $\{i,c\}$; so $\Gamma=E-\sum_c\ell_{j\bar\jmath}$, one index $j$ for each pair $c$.
By \eqref{eq:Vcomplex} and $H\ge B$, $nV_c+B\le T_j+\ell_{j\bar\jmath}$ for $j$ in an occupied pair $c$; for an unoccupied pair the right-hand side is at least $0$. Summing over all roots, and using $\sum_jT_j=2E$,
\begin{equation}\label{eq:reserve}
 2n\sum_cV_c\ \le\ 4E-2\Gamma-nB+2B\,I .
\end{equation}

\begin{proposition}\label{prop:paid}
\[
 \bigl(N(F)-s\bigr)B\ \le\ 2\sum_cV_c-\sigma B\,I+\frac{2\Gamma}n .
\]
\end{proposition}
\begin{proof}
Call a pair $c$ \emph{high} if $V_c>\rho$. By Lemma~\ref{lem:twop} exactly one point assigned to a high pair has $t>\rho$. Let $U$ be the set of the other points of $S$, and $w_c$ the maximum of $t$ over the points of $U$ assigned to $c$
(zero if there is none); so $w_c\le\rho$, and $w_c=V_c$ if $c$ is not high.

Let $\Ac$ be the set of pairs whose list in $U$ is not empty. For $i\in\Ac$ let $P_i$ be the last member of this list, $f(i)$ the pair to which $P_i$ is assigned, and $d_c=\#\{i\in\Ac:f(i)=c\}$.
If $f(i)=c\ne i$, then $f(c)\ne i$: indeed $P_i$ is also in the list of $c$, so $t_{P_i}\le t_{P_c}$; if $f(c)=i$, then likewise $t_{P_c}\le t_{P_i}$, so $P_i=P_c$, as both are in the list of $i$, and then $i=c$.

For each pair $c$ with $d_c>0$ remove from $U$ the largest point of $U$ assigned to $c$, except when $c$ is high and $d_c=1$; let $X$ be the set of the remaining points. For $i\in\Ac$ and a root $j$ of $i$ put
\[
 \psi_i=\max\Bigl(0,\ \log\prod_{P\in X}b_j(P)\Bigr) ;
\]
it is the same for both roots of $i$. By \eqref{eq:beta}, $|X|\,B\le2\sum_{i\in\Ac}\psi_i$.
Let $c=f(i)$. As in the proof of Proposition~\ref{prop:count}, the ratios up to $P_i$ telescope to at most $R_{P_i}$.
If $P_i\in X$, apply Lemma~\ref{lem:step} once more, using a nearest root in $c$.
The target is the removed point assigned to $c$, except when $c$ is high and $d_c=1$, in which case it is the unique point assigned to $c$ above $\rho$.
Thus
\begin{equation}\label{eq:psi}
 \psi_i\le
 \begin{cases}
 V_c & \text{if $c$ is high and $d_c=1$},\\
 w_c & \text{otherwise}.
 \end{cases}
\end{equation}

\emph{Lists which end in another pair.} Let $i\in\Ac$ with $c=f(i)\ne i$. We claim that
\begin{equation}\label{eq:arrows}
 4\,\psi_i\ \le\ \Gamma_{ic} .
\end{equation}
Let $j$ be a root of $i$ and $l$ a root of $c$. Since $l$ is a nearest root of $P_i$ and $P_i$ is in the list of $j$, \eqref{eq:tri} gives $\del_{jl}\le2\la_j(P_i)<R_{P_i}^{-2}$. The product of $b_j$ over the members of
$X$ in the list of $j$ other than $P_i$ is at most $R_{P_i}$. If $P_i\notin X$, this gives $\psi_i\le t_{P_i}\le\ell_{jl}$. If $P_i\in X$, then by \eqref{eq:binlist}
\[
 \prod_{P\in X}b_j(P)\ \le\ R_{P_i}\,b_j(P_i)\ \le\ \frac1{2R_{P_i}\,\la_j(P_i)}\ \le\ \frac1{R_{P_i}\,\del_{jl}},
\]
and again $\psi_i\le\ell_{jl}$. There are four such $(j,l)$, which proves \eqref{eq:arrows}. By the remark on $f$ above, different $i$ with $f(i)\ne i$ give different unordered pairs $\{i,f(i)\}$. Hence
\begin{equation}\label{eq:arrowsum}
 4\sum_{i\in\Ac,\ f(i)\ne i}\psi_i\ \le\ \Gamma .
\end{equation}

\emph{The count.} For a pair $c$ let $Y_c$ be the sum of $2\sum_{f(i)=c}\psi_i$, of $B$ if $c$ is high, and of $B$ if a point assigned to $c$ was removed. Then $N(F)\,B\le\sum_cY_c$. Let
$Y'_c=Y_c-\frac8n\sum_{f(i)=c,\ i\ne c}\psi_i$. We claim that
\begin{equation}\label{eq:localpaid}
 Y'_c\ \le\ d_cB+2V_c-\sigma B\,(d_c-1)-\sigma B\,\ind_{\{c\ \mathrm{unoccupied}\}} .
\end{equation}
\emph{$d_c=0$.} If $c$ is unoccupied, both sides are $0$. Otherwise $Y'_c$ is $B$ if $c$ is high and $0$ if not, and $B<2\rho<2V_c$ in the first case.

\emph{$d_c=1$.} One point assigned to $c$ is either removed or above $\rho$, and $Y'_c\le B+2V_c$ by \eqref{eq:psi}.

\emph{$d=d_c\ge2$.} At most one $i$ with $f(i)=c$ is $c$ itself, so by \eqref{eq:psi} the terms with $\psi_i$ contribute at most $2w_c+(d-1)(2-\frac8n)w_c$ to $Y'_c$, and $(2-\frac8n)w_c\le(1-\sigma)B$.
If $c$ is not high, $w_c=V_c$ and $Y'_c\le B+2V_c+(d-1)(1-\sigma)B$, which is \eqref{eq:localpaid}. If $c$ is high, apply \eqref{eq:second} to the largest point of $U$ assigned to $c$ and the point above $\rho$:
$(4-\frac8n)w_c\le2V_c-\sigma B$. Hence
\[
 Y'_c\ \le\ 2B+(d-2)(1-\sigma)B+2V_c-\sigma B=dB+2V_c-(d-1)\sigma B .
\]

Finally $\sum_c\bigl(d_c-\sigma(d_c-1)\bigr)=(1-\sigma)|\Ac|+\sigma s\le s$, and by \eqref{eq:arrowsum}, $\sum_cY_c\le\sum_cY'_c+2\Gamma/n$. Summing \eqref{eq:localpaid} over $c$ proves the proposition.
\end{proof}

\begin{proof}[Proof of Theorem~\ref{thm:complex}\textup{(b)}]
Multiply Proposition~\ref{prop:paid} by $n$ and add \eqref{eq:reserve}; the terms with $\Gamma$ and with $I$ cancel. With \eqref{eq:B},
\begin{equation}\label{eq:complexsum}
 n\bigl(N(F)-s\bigr)B\ \le\ 4E-nB\ <\ (3n-4)B .
\end{equation}
Therefore $N(F)<s+3$.
\end{proof}

\begin{corollary}\label{cor:sharpcond}
Let $r=0$, $n=2s\ge6$ and $|D|>(25/2)^{n(n-1)}$. If $4E<3nB$, that is, if $d>(\frac n2-2)H+n(n-1)\log2+\frac32n^2\log\frac52$ for a minimal form, then $N(F)\le s+1$.
\end{corollary}
\begin{proof}
By \eqref{eq:complexsum}, $n(N(F)-s)B\le4E-nB<2nB$. The two forms of the condition are equivalent by \eqref{eq:E}.
\end{proof}

\section{The conductor of a cross-ratio: proof of Theorem~\ref{thm:cond}}\label{sec:cond}

In this section $F(x,y)=\prod_{i=1}^n(x-\alpha_iy)\in\Z[x,y]$ is irreducible with $F(1,0)=1$; minimality and \eqref{eq:Dlarge} are not used. For a solution $P$ of \eqref{eq:thue0} the numbers
$L_i(P)$ are algebraic integers with product $\pm1$, hence units.

Let $Q$ be a solution and $a,b,c$ distinct. Put $A_1=(\alpha_b-\alpha_c)L_a(Q)$, $A_2=(\alpha_c-\alpha_a)L_b(Q)$, $A_3=(\alpha_a-\alpha_b)L_c(Q)$. Then $A_1+A_2+A_3=0$,
$u_{abc}(Q)=-A_1/A_2$ and $1-u_{abc}(Q)=-A_3/A_2$. So $u_{abc}(Q)\ne0,1$, and at a prime $w$ of $E=\Q(\alpha_a,\alpha_b,\alpha_c)$ both $u_{abc}(Q)$ and $1-u_{abc}(Q)$ are units if and only if the three differences
$\alpha_b-\alpha_c$, $\alpha_c-\alpha_a$, $\alpha_a-\alpha_b$ have the same valuation at $w$.

Let $P,Q$ be solutions with $\Delta=|\det(P,Q)|\ne0$, and $a\ne b$. Then $u_{ab}(P,Q)$ is a unit and
\[
 1-u_{ab}(P,Q)=\frac{(\alpha_b-\alpha_a)\det(P,Q)}{L_b(P)\,L_a(Q)}\ne0 .
\]
So at a prime $w$ of $E=\Q(\alpha_a,\alpha_b)$ which does not divide $\Delta$, the number $1-u_{ab}(P,Q)$ is a unit if and only if $\alpha_a-\alpha_b$ is.

\begin{proof}[Proof of Theorem~\ref{thm:cond}]
Let $J$ be the set of the three, respectively two, chosen indices, and $E$ the field generated by the roots $\alpha_i$, $i\in J$. Call a prime $w$ of $E$ \emph{bad} if $u$ or $1-u$ is not a unit at $w$,
where $u$ is the cross-ratio in question.

Fix a prime $p$ and an extension $v$ of the $p$-adic valuation to an algebraic closure $\overline{\Q_p}$, with $v(p)=1$. Let
$\gamma_1,\dots,\gamma_n$ be the roots of $f$ in $\overline{\Q_p}$. For $k\ne l$ put
$\nu(k,l)=v(\gamma_k-\gamma_l)\ge0$, and $s_k=v(f'(\gamma_k))=\sum_{l\ne k}\nu(k,l)$; then $\sum_ks_k=v_p(D)$.

An embedding $\sigma$ of $E$ in $\overline{\Q_p}$ is determined by the images $\gamma_{\sigma(i)}$ of the $\alpha_i$, $i\in J$. A prime $w\mid p$ of $E$, with ramification index $e_w$ and
residue degree $f_w$, corresponds to $e_wf_w$ embeddings; for each of them the completion of $E$ at $w$ is identified with the field
$E_\sigma$ generated over $\Q_p$ by the $\gamma_{\sigma(i)}$. Write $e(\sigma)=e_w$, and let $\delta(\sigma)=v(\fD_{E_\sigma/\Q_p})$ be the valuation of the different. Then
\begin{equation}\label{eq:localsum}
 v_p(\mathrm{disc}\,E)=\sum_\sigma\delta(\sigma),\qquad
 \sum_{w\mid p,\ w\ \mathrm{bad}}\log \Nm(w)=\log p\sum_{\sigma\ \mathrm{bad}}\frac1{e(\sigma)},
\end{equation}
where $\sigma$ is called bad if its prime is. We claim that for every $\sigma$,
\begin{equation}\label{eq:spade}
 \delta(\sigma)\ \le\ \sum_{i\in J}s_{\sigma(i)}-\sum_{\{i,j\}\subset J}\nu(\sigma(i),\sigma(j)) .
\end{equation}
Adjoin the roots $\gamma_{\sigma(i)}$, $i\in J$, to $\Q_p$ one after another. If $E'$ is a finite extension of $\Q_p$ with ring of integers
$\cO$, and $\gamma$ is a root of a monic polynomial $g\in\cO[X]$, then the different of $E'(\gamma)/E'$ divides
$g'(\gamma)$: it divides $m'(\gamma)$ for the minimal polynomial $m$ of $\gamma$ over $E'$, because the dual of $\cO[\gamma]$ for the trace form is $m'(\gamma)^{-1}\cO[\gamma]$ and contains the dual of the
ring of integers of $E'(\gamma)$; and $g=mq$ with $q\in\cO[X]$ gives
$g'(\gamma)=m'(\gamma)q(\gamma)$. At each step apply this to the polynomial obtained from $f$ by dividing out the linear factors of the roots already adjoined; its derivative at the new root $\gamma_k$
is $f'(\gamma_k)$ divided by the differences of $\gamma_k$ and the earlier roots. Since the different is multiplicative in towers, \eqref{eq:spade} follows.

Suppose $\sigma$ is bad. In case \textup{(a)} the three valuations $\nu(\sigma(i),\sigma(j))$ are not all equal, so one of them is positive; they lie in $e(\sigma)^{-1}\Z$, so their sum is at least $1/e(\sigma)$.
In case \textup{(b)}, if $p\nmid\Delta$, then $\nu(\sigma(a),\sigma(b))\ge1/e(\sigma)$ for the same reason. So in these cases \eqref{eq:spade} gives
\begin{equation}\label{eq:badsum}
 \frac{\ind_{\sigma\ \mathrm{bad}}}{e(\sigma)}+\delta(\sigma)\ \le\ \sum_{i\in J}s_{\sigma(i)} .
\end{equation}
In case \textup{(b)} with $p\mid\Delta$ we add $1/e(\sigma)$ to the right-hand side of \eqref{eq:badsum} for every $\sigma$; the sum of these terms over the embeddings above $p$ is $\sum_{w\mid p}f_w\le[E:\Q]$.

Since $f$ is irreducible over $\Q$, for each $i\in J$ every $\gamma_k$ is the image of $\alpha_i$ for exactly $[E:\Q]/n$ embeddings. Summing \eqref{eq:badsum} over $\sigma$ and using \eqref{eq:localsum},
\[
 \frac1{\log p}\sum_{w\mid p,\ w\ \mathrm{bad}}\log \Nm(w)+v_p(\mathrm{disc}\,E)\ \le\ \frac{|J|\,[E:\Q]}n\,v_p(D)+[E:\Q]\,\ind_{\{|J|=2,\ p\mid\Delta\}} .
\]
Multiply by $\log p/[E:\Q]$ and sum over $p$, using $\sum_{p\mid\Delta}\log p\le\log\Delta$.
\end{proof}
\begin{remark}
If $D$ is squarefree, there is equality in Theorem~\ref{thm:cond}\textup{(a)}. Indeed, let $p\mid D$. Then $p$ is odd, $f$ modulo $p$ has exactly one double root and no other multiple root, and by Hensel's lemma exactly two of the
$\gamma_k$ are congruent, with $\nu=\frac12$ and $s_k=\frac12$ for both; all other $\nu$ and $s_k$ vanish. An embedding $\sigma$ whose triple contains none, one, or both of these two roots has
$(\delta(\sigma),\ind_{\sigma\,\mathrm{bad}}/e(\sigma))=(0,0)$, $(\frac12,0)$, $(\frac12,\frac12)$ respectively, and the right-hand side of \eqref{eq:badsum} is $0$, $\frac12$, $1$.
\end{remark}

\section{Heights under \texorpdfstring{\textup{(ABC$_b$)}}{(ABC-b)}}\label{sec:abc}

We return to a minimal form satisfying \eqref{eq:Dlarge}, and assume \ABC\ with $b=n(n-1)(n-2)$. Constants $C_1,C_2,\dots$ depend only on $n$, $\eta$ and the constants in \ABC.

\begin{proposition}[One solution]\label{prop:window}
For every $\eta>0$ there is $C_1$ such that every $Q\in S$ with a nearest root $i$ satisfies
\begin{equation}\label{eq:window}
 nt_Q\ \le\ 3(1+\eta)\,d-H+\frac{n+1}{n-1}\,T_i+C_1 .
\end{equation}
\end{proposition}
\begin{proof}
For an ordered triple $(a,b,c)$ of distinct indices write $u_{abc}=u_{abc}(Q)$. By \ABC\ and Theorem~\ref{thm:cond}\textup{(a)}, $h(u_{abc})\le3(1+\eta)d/n+C(b,\eta)$ for every triple.
Let $\bar h$ be the mean of $h(u_{abc})$ over all triples. Compute the heights in the splitting field of $f$, and fix one embedding of it in $\C$. Every other complex embedding permutes the roots, hence the triples, and $Q$ is rational;
so $\bar h$ is at least the mean over all triples of $\log^+|u_{abc}|$, computed in $\C$. Keep the triples whose middle index is $i$; they are a fraction $1/n$ of all triples. By \eqref{eq:u},
$|u_{aic}|=\del_{ic}\,\la_a(Q)/(\del_{ca}\,\la_i(Q))$, and $\la_a(Q)\ge\del_{ia}/2$. Therefore
\[
 \log|u_{aic}|\ \ge\ -\log\la_i(Q)-\ell_{ic}-\ell_{ia}+\ell_{ca}\ \ge\ -\log\la_i(Q)-\ell_{ic}-\ell_{ia} .
\]
The mean of $\ell_{ia}+\ell_{ic}$ over the pairs $(a,c)$ is $2T_i/(n-1)$. With \eqref{eq:local} we get $n\bar h\ge H+nt_Q-T_i-2T_i/(n-1)$.
\end{proof}

\begin{corollary}\label{cor:big}
There is $D_2(n)$ such that for $|D|>D_2(n)$ every $Q\in S$ satisfies
\[
 nt_Q\ \le\ \Bigl(6n-\frac{13}2\Bigr)B-\kappa E,\qquad \kappa=5-\frac2{n-1} .
\]
In particular $t_Q<6B$.
\end{corollary}
\begin{proof}
Use \eqref{eq:window} with $\eta=1/(24n)$, $T_i\le E$, and $d=2(n-1)H-2E+n(n-1)\log2$ from \eqref{eq:E}. The coefficient of $H$ is at most $6n-7+\frac14$ and that of $E$ is at most $-\kappa$.
Since $H-B$ depends only on $n$ and $H\to\infty$ with $|D|$, the constant is absorbed.
\end{proof}

\begin{proposition}[Two solutions]\label{prop:pair}
Let $P\ne Q$ be points of $S$ assigned to the same class, with a common nearest root $i$ and $t_P\le t_Q$, and let $\Delta=|\det(P,Q)|$. For every $\eta>0$ there is $C_2$ such that
\begin{equation}\label{eq:key}
 (n-2)\,t_P\ \le\ T_i-H+\frac{2(1+\eta)}n\,d+\eta\log\Delta+C_2 .
\end{equation}
\end{proposition}
\begin{proof}
For an ordered pair $(a,b)$ of distinct indices write $u_{ab}=u_{ab}(P,Q)$, and let $\bar h$ be the mean of $h(u_{ab})$ over the $n(n-1)$ pairs. By \ABC\ and Theorem~\ref{thm:cond}\textup{(b)},
\[
 \bar h\ \le\ (1+\eta)\Bigl(\frac{2d}n+\log\Delta\Bigr)+C(b,\eta) .
\]
As in the proof of Proposition~\ref{prop:window}, $n(n-1)\bar h$ is at least the sum of $\log^+|u_{ab}|$ over all ordered pairs, computed in $\C$. Keep the pairs with $a=i$, and use
$\log^+|u|\ge\log|1-u|-\log2$. By the formula for $1-u_{ab}$ in Section~\ref{sec:cond},
$|1-u_{ij}|=\Delta\,\del_{ij}/(R_PR_Q\,\la_j(P)\,\la_i(Q))$. Hence, with \eqref{eq:prod} for $P$ and $\sum_{j\ne i}\log\del_{ij}=(n-1)\log2-T_i$,
\begin{align*}
 n(n-1)\bar h
 &\ge\sum_{j\ne i}\log\frac{\Delta\,\del_{ij}}{2R_PR_Q\,\la_j(P)\,\la_i(Q)}\\
 &=(n-1)\bigl(\log\Delta-t_P-t_Q-\log\la_i(Q)\bigr)-T_i+H+nt_P+\log\la_i(P) .
\end{align*}
Since $Q$ is in the list of $i$, \eqref{eq:tri} gives $\la_i(P)\ge\Delta/(2R_PR_Q)$; and $-\log\la_i(Q)\ge H+nt_Q-T_i$ by \eqref{eq:local}. Inserting both,
\[
 n(n-1)\bar h\ \ge\ n\log\Delta+n(n-2)\,t_Q+n(H-T_i)-\log2 .
\]
Comparing with the upper bound for $\bar h$,
\[
 (n-2)(t_Q-\log\Delta)+H-T_i\ \le\ \frac{2(n-1)(1+\eta)}n\,d+(n-1)\eta\log\Delta+C .
\]
Finally $\Delta/(2R_PR_Q)\le\la_i(P)\le\exp(T_i-H-nt_P)$ gives $t_Q-\log\Delta\ge(n-1)t_P+H-T_i-\log2$. Insert this and divide by $n-1$.
\end{proof}

\section{Proof of Theorem~\ref{thm:abc}\textup{(a)}}\label{sec:large-degree}

Let $n\ge23$ and let $|D|$ be large in terms of $n$; in particular Corollary~\ref{cor:big} holds.

\emph{Step 1: of two points assigned to the same class, the smaller has $t<\tau$.} Let $t=t_P\le V=t_Q$ be as in Section~\ref{sec:two}. By \eqref{eq:massz} and \eqref{eq:tangent} with $a=3$,
\[
 E\ \ge\ \tfrac52(nt+B)-\tfrac92(t+V) .
\]
If $t\ge\tau=(\frac12-\frac1n)B$, then Corollary~\ref{cor:big} for $V$ gives
\[
 \Bigl(1-\frac{9\kappa}{2n}\Bigr)\frac EB\ \ge\ \frac{5n}4-\frac{117}4+\frac{135}{4n} .
\]
For $n\ge23$ the coefficient on the left is positive, and the right-hand side exceeds $(1-\frac{9\kappa}{2n})(n-1)$ by $\frac{n-23}4+\frac9{4n}>0$. This contradicts \eqref{eq:B}.

\emph{Step 2.} Remove from $S$ one point of largest $t$ assigned to each occupied real class, and let $S'$ be the rest; so $N(F)\le|S'|+r$. By Step~1 the real classes have $V_c<\tau$ in $S'$, and by
Lemma~\ref{lem:two} the non-real classes satisfy the hypotheses of Proposition~\ref{prop:count}. So \eqref{eq:countbound} holds for $S'$.

\emph{Step 3: real classes.} Let $i$ be a real root whose class is occupied in $S'$. Apply Proposition~\ref{prop:pair} with $\eta=1/(200n)$ to the largest remaining point $P$ and the removed point $Q$. Here $\Delta\le2R_PR_Q$, so
$\log\Delta\le12H+\log2$ by Corollary~\ref{cor:big}, and $d\le2(n-1)H+n(n-1)\log 2$. Thus $2\eta d/n+\eta\log\Delta\le16\eta H+C$, and for $|D|$ large
\begin{equation}\label{eq:real}
 (n-2)\,V_i\ \le\ T_i-H+\frac{2d}n+\frac H{4n} .
\end{equation}

\emph{Step 4: $s\ge1$.} Multiply \eqref{eq:real} by $n/(n-2)\le2$ and use $T_i\ge0$, $H\ge B$: for a real root in an occupied class,
\[
 nV_i\ \le\ 2T_i-B+\frac{2d}{n-2}+\frac H{2n} .
\]
For a non-real root in an occupied class, $nV_i\le2T_i-B$ by \eqref{eq:Vcomplex}. For a root in an unoccupied class $nV_i=0$, and the right-hand sides are at least $-B$; the term $n\sigma B\,I=2B\,I$ of
\eqref{eq:countbound} covers this. Summing over all roots, with $r\le n-2$ and \eqref{eq:E},
\[
 n\bigl(|S'|-K\bigr)B\ \le\ 4E-nB+\frac{2r}{n-2}\,d+\frac H2\ \le\ 4(n-1)H-nB+\frac H2+C\ <\ 3nB
\]
for $|D|$ large. Hence $|S'|\le K+2$ and $N(F)\le2r+s+2$.

\emph{Step 5: $s=0$.} Here $K=n$. Suppose first that $E\ge\frac54H$. Multiply \eqref{eq:countbound} by $n-2$ and use \eqref{eq:real}; for an unoccupied class the right-hand side of \eqref{eq:real} is at least
$-H$, and $(n-2)\sigma B\ge H$ for $|D|$ large. So
\[
 (n-2)\bigl(|S'|-n\bigr)B\ \le\ 2E-nH+2d+\frac H4=(3n-4)H-2E+\frac H4+C\ \le\ \Bigl(3n-\frac{25}4\Bigr)H+C\ <\ 3(n-2)B,
\]
and $|S'|\le n+2$, $N(F)\le2n+2$.

Suppose now that $E<\frac54H$. Then \eqref{eq:real} and $d\le2(n-1)H+C$ give $V_i\le W$ for all classes, with $W=5H/(n-2)$. Suppose $|S'|>n$. Then some $P\in S'$ is not the last member of any list of $S'$.
Put $p_i=\max(0,\log b_i(P))$, so that $\sum_ip_i\ge B$ by \eqref{eq:beta}. If $p_i>0$, then $P$ is in the list of $i$, and by Lemma~\ref{lem:step}, $p_i$ is at most $t$ at the next member of this list, hence $p_i\le W$.
By \eqref{eq:binlist}, $p_i\le\max(0,-\log(2\la_i(P)))$, so $\ell_{ij}\ge\min(p_i,p_j)$ by \eqref{eq:tri}. As in \eqref{eq:tangent}, and since $x^2/(2W)-x/2$ increases for $x\ge W/2$,
\[
 E\ \ge\ \sum_{i<j}\min(p_i,p_j)\ \ge\ \frac{B^2}{2W}-\frac B2\ >\ \frac54H
\]
for $|D|$ large, because $B/H\to1$ and $\frac{n-2}{10}-\frac12>\frac54$. This is a contradiction; so $|S'|\le n$ and $N(F)\le2n$. \qed

\section{Proof of Theorem~\ref{thm:abc}\textup{(b)}}\label{sec:small-degree}

Let $n\ge4$, $\eta=\frac1{200}$, and let $|D|$ be large in terms of $n$. Put $c_0=\binom n2\log2$, so that $E=(n-1)H-\frac d2+c_0$ and $d\le2(n-1)H+2c_0$.

\begin{lemma}\label{lem:gapwindow}
Let $P\ne Q$ be points of $S$ assigned to the same class, with a common nearest root $i$ and $t_P\le t_Q$. Then
\begin{equation}\label{eq:gapwindow}
 n(n-1)\,t_P\ \le\ 3(1+\eta)\,d-(n+1)H+\frac{n^2+1}{n-1}\,T_i+C_3 .
\end{equation}
\end{lemma}
\begin{proof}
As at the end of the proof of Proposition~\ref{prop:pair}, $t_Q\ge(n-1)t_P+H-T_i-\log2$. Combine this with \eqref{eq:window} for $Q$.
\end{proof}

We shall use \eqref{eq:gapwindow} with three bounds for $T_i$. Put $\gamma_n=3(1+\eta)-\frac{n^2+1}{2(n-1)}$; then $\gamma_4=\frac16+3\eta$, and $\gamma_n\le-\frac14+3\eta<0$ for $n\ge5$.

\smallskip\emph{The general bound.} With $T_i\le E$, \eqref{eq:gapwindow} becomes $n(n-1)t_P\le n(n-1)H+\gamma_nd+C$. For $n\ge5$ this gives $t_P<H$. For $n=4$, $d\le6H+2c_0$ gives
$t_P\le(\frac{13}{12}+\frac32\eta)H+C<\frac{11}{10}H$. Let $\theta_0=1$ if $n\ge5$ and $\theta_0=\frac{11}{10}$ if $n=4$. So:
\begin{equation}\label{eq:G1}
 \text{of two points assigned to the same class, the smaller has }t<\theta_0H .
\end{equation}

\smallskip\emph{Case 1: no point with $t>H$ is assigned to a non-real class.} Let $U=\{P\in S:t_P\le\theta_0H\}$. By Proposition~\ref{prop:ordinary}, $(|U|-K)B\le n\theta_0H<(n+1)B$, so $|U|\le K+n$.
The points outside $U$ are assigned to real classes, at most one to each by \eqref{eq:G1}. Hence $N(F)\le K+n+r=3(r+s)$.

\smallskip\emph{Case 2: a point $Q_*$ with $t_*=t_{Q_*}>H$ is assigned to a non-real class $\{a,\bar a\}$.} By Lemma~\ref{lem:nonreal}:
\begin{equation}\label{eq:G2}
 \text{every point assigned to another non-real class has }t<(1-\tfrac4n)B .
\end{equation}
By \eqref{eq:Vcomplex}, $\ell_{a\bar a}\ge nt_*+H-T_a>(n+1)H-E=2H+\frac d2-c_0$. If $\beta\notin\{a,\bar a\}$, the pair $\{a,\bar a\}$ does not contribute to $T_\beta$, so
\[
 T_\beta\ \le\ E-\ell_{a\bar a}\ <\ (n-3)H-d+2c_0 .
\]
Insert this in \eqref{eq:gapwindow}. The coefficient of $d$ is $3(1+\eta)-\frac{n^2+1}{n-1}<0$, and the coefficient of $H$ is
\[
 \frac{(n^2+1)(n-3)}{n-1}-(n+1)=n(n-1)\Bigl(1-\frac2n-\frac4{(n-1)^2}\Bigr) .
\]
So:
\begin{equation}\label{eq:G3}
 \text{of two points assigned to a class other than }\{a,\bar a\},\text{ the smaller has }t<(1-\tfrac2n)H .
\end{equation}

\emph{Case 2a: $\ell_{ai}\le(2-\frac4n)H+\log2$ for every $i\notin\{a,\bar a\}$.} Let $U$ consist of the points with $t\le(1-\frac2n)H$ and of all points assigned to non-real classes. Let $P\in U$ with
$t_P>(1-\frac2n)H$. By \eqref{eq:G2}, $P$ is assigned to $\{a,\bar a\}$. It is in no list $U_i$ with $i\notin\{a,\bar a\}$: otherwise $\la_a(P)\le\la_i(P)<1/(2R_P^2)$, so
$\del_{ai}<R_P^{-2}$ by \eqref{eq:tri} and $\ell_{ai}>\log2+2t_P$, against the assumption. So $v_i\le(1-\frac2n)H$ for $i\notin\{a,\bar a\}$, while
$v_a=v_{\bar a}\le\max\bigl((1-\frac2n)H,\,(2E-H)/n\bigr)\le(2-\frac3n)H+C$ by \eqref{eq:Vcomplex}. By Proposition~\ref{prop:ordinary},
\[
 \bigl(|U|-K\bigr)B\ \le\ (n-2)\Bigl(1-\frac2n\Bigr)H+2\Bigl(2-\frac3n\Bigr)H+C=\Bigl(n-\frac2n\Bigr)H+C\ <\ nB,
\]
so $|U|\le K+n-1$. The points outside $U$ are assigned to real classes and have $t>(1-\frac2n)H$, at most one for each class by \eqref{eq:G3}. Hence $N(F)\le K+n-1+r<3(r+s)$.

\emph{Case 2b: $\ell_{a\gamma}>(2-\frac4n)H+\log2$ for some root $\gamma\notin\{a,\bar a\}$.} Then also $\ell_{\bar a\bar\gamma}=\ell_{a\gamma}$, and $\ell_{a\bar a}>(2-\frac4n)H$. For every root $\beta$, one of the
pairs $\{a,\bar a\}$, $\{a,\gamma\}$, $\{\bar a,\bar\gamma\}$ does not contain $\beta$. Hence, for every $\beta$,
\[
 T_\beta\ <\ E-\Bigl(2-\frac4n\Bigr)H=\Bigl(n-3+\frac4n\Bigr)H-\frac d2+c_0 .
\]
Insert this in \eqref{eq:gapwindow}. The coefficient of $d$ is $\gamma_n$, and the coefficient of $H$ is
\[
 \frac{(n^2+1)(n-3+\frac4n)}{n-1}-(n+1)=n(n-1)\Bigl(1-\frac2n+\frac4{n^2(n-1)^2}\Bigr) .
\]
For $n\ge5$ this gives $t_P<(1-\frac1n)H$. For $n=4$, with $d\le6H+2c_0$, it gives $t_P\le(\frac12+\frac1{36}+\frac1{12}+\frac32\eta)H+C<\frac34H$. So in this case, of two points assigned to the same class the smaller has
$t<(1-\frac1n)H$. Let $U=\{P\in S:t_P\le(1-\frac1n)H\}$. By Proposition~\ref{prop:ordinary}, $(|U|-K)B\le(n-1)H<nB$, so $|U|\le K+n-1$. Outside $U$ there is at most one point for each real class and for
$\{a,\bar a\}$, and none for the other non-real classes by \eqref{eq:G2}. Hence $N(F)\le K+n-1+r+1=3(r+s)$. \qed

\begin{remark}
In \cite{A} the count has three parts: an estimate of the type of Proposition~\ref{prop:ordinary} for $0<y<M^2$, the gap principle up to $M^{1+(n-1)^2}$, and an exponential gap principle with linear forms in logarithms beyond.
Under \ABC\ there are no solutions beyond $M^6$ by Corollary~\ref{cor:big}, and the gap principle can be used from about $M$ on.
\end{remark}

\section{Examples, and root fields containing an imaginary quadratic field}\label{sec:examples}

\begin{proof}[Proof of Proposition~\ref{prop:example}]
If $F_T(x,y)=G_T(x,y)^2+y^{2s}=1$ with integers $x,y$, then either $y=0$ and $x=\pm1$, or $y=\pm1$ and $G_T(x,y)=0$. So the solutions are $(1,0)$ and $(jT,1)$, $1\le j\le s$, up to sign, and $N(F_T)=s+1$.
Clearly $F_T$ has no real roots. Suppose $F_T(X,1)=AB$ with monic $A,B\in\Z[X]$ of positive degree, $\deg A\le s$. Both are positive on $\R$, so $A(jT)=B(jT)=1$ for $1\le j\le s$. Then $A-1$ has $s$ distinct
roots, so $\deg A=\deg B=s$ and $A=B=G_T(X,1)+1$, which is impossible. So $F_T$ is irreducible. A root $\alpha$ satisfies $G_T(\alpha,1)^2=-1$, so $\Q(\alpha)$ contains $\sqrt{-1}$.

Let $g(X)=\prod_{j=1}^s(X-j)$, so that $G_T(X,1)=T^sg(X/T)$. The discriminant of $f=G_T(X,1)^2+1$ is, up to sign, the resultant of $f$ and $f'=2G_T(X,1)G_T'(X,1)$. The resultant of $f$ and $G_T(X,1)$ is $\pm1$, and the
roots of $G_T'(X,1)$ are the numbers $Tc$ with $g'(c)=0$. Hence
\begin{equation}\label{eq:example}
 |D(F_T)|=(2s)^{2s}\prod_{g'(c)=0}\bigl(1+T^{2s}g(c)^2\bigr) .
\end{equation}
The $s-1$ roots of $g'$ are real and are not roots of $g$. So $|D(F_T)|\to\infty$ as $T\to\infty$.
\end{proof}

\begin{remark}
For $2s\ge6$ and $T$ large the forms $F_T$ satisfy the condition of Corollary~\ref{cor:sharpcond}: by \eqref{eq:example}, $d=2s(s-1)\log T+O_s(1)$, while $H\le2s\log T+O_s(1)$ for $F_T$ and hence for a minimal form in its class.
\end{remark}

\begin{proof}[Proof of Theorem~\ref{thm:quad}]
If \eqref{eq:thue0} has no solution there is nothing to prove; otherwise we may assume that $F$ is monic in $x$, with a root $\alpha$. Let $g_0(X,Y)=\Nm_{\Q(\alpha)/L}(X-\alpha Y)$. It is a form of degree $s$ with coefficients in the ring of integers $\cO_L$, and
$F=g_0\,\bar g_0$. So $g_0(P)\in\cO_L^\times$ for every solution $P$ of \eqref{eq:thue0}.

Group the solutions by the class of $g_0(P)$ in $\cO_L^\times/\{\pm1\}$; this is well defined because $g_0(-P)=(-1)^sg_0(P)$. A group has at most $s$ members: if $g_0(P)=\pm\epsilon$, then $P$ is a zero of
the form $\bar\epsilon g_0-\epsilon\bar g_0$ of degree $s$. This form is not zero, since otherwise $g_0/\epsilon$ would have rational coefficients and $F$ would be the square of it.
If $L$ is neither $\Q(\sqrt{-1})$ nor $\Q(\sqrt{-3})$, then $\cO_L^\times=\{\pm1\}$, there is one group, and $N(F)\le s$.

Let $P,Q$ be solutions in different groups, and $m=|\det(P,Q)|$. Completing $P$ to a basis of $\Z^2$ shows $Q\equiv aP$ modulo $m$ for an integer $a$, so
$g_0(Q)\equiv a^sg_0(P)$ modulo $m\cO_L$. Hence $m$ divides the determinant of the coordinates of the units $g_0(P)$, $g_0(Q)$ in a $\Z$-basis of $\cO_L$. In the basis $1,\sqrt{-1}$ the classes of units are represented by
$1,\sqrt{-1}$; in the basis $1,\omega$ with $\omega^2+\omega+1=0$ they are represented by $1,\omega,\omega^2=-1-\omega$. In both cases two different classes have determinant $\pm1$. So $m=1$.

Two distinct solutions $X,Y$ have at most two common neighbours, that is, solutions $Z$ modulo sign with $|\det(X,Z)|=|\det(Y,Z)|=1$: the two determinants determine $Z$ once their signs are chosen.
If some group has at least three members, there is at most one solution outside it, because two solutions outside would have three common neighbours. Then $N(F)\le s+1$.

Suppose every group has at most two members. If there are at most two groups, $N(F)\le4$. If there are three groups, take one member of each; they are pairwise neighbours, and after a unimodular substitution and
changes of sign they are $(1,0)$, $(0,1)$, $(1,1)$. A further member of one of the groups is a common neighbour of the chosen members of the other two. This leaves only $(1,2)$, $(2,1)$ and $(1,-1)$, respectively. Any two of these
have determinant $\pm3$ and lie in different groups, so at most one of them occurs. Again $N(F)\le4\le s+1$ for $s\ge3$.
\end{proof}

\begin{proof}[Proof of Proposition~\ref{prop:example2}]
Choose $\xi\in\cO_L\setminus\Z$ and a rational prime $p$ which is unramified in $L$ and does not divide $\Nm_{L/\Q}(\xi)$; put $\upsilon=p\,\xi$. For an integer $T\ge1$ let
\[
 g_T=X^s+\upsilon\,Y\prod_{j=1}^{s-1}(Y-jTX),\qquad F_T=g_T\,\bar g_T\in\Z[X,Y] .
\]
At a prime of $L$ above $p$ the polynomial $g_T(X,1)$ is an Eisenstein polynomial, so it is irreducible over $L$. If $\alpha$ is a root of it, then $\prod_j(1-jT\alpha)\ne0$ and
$\upsilon=-\alpha^s/\prod_j(1-jT\alpha)\in\Q(\alpha)$. So $\Q(\alpha)$ contains $L$, it has degree $2s$, $F_T$ is irreducible, and $\alpha$ is not real. Since $g_T(1,jT)=1$ for $0\le j\le s-1$, we have
$N(F_T)\ge s$, and $N(F_T)=s$ by Theorem~\ref{thm:quad}.

Let $P_0(z)=\prod_{j=1}^{s-1}(1-jz)$. Then $T^sg_T(z/T,1)=z^s+\upsilon T^sP_0(z)$. The polynomial $sP_0-zP_0'$ has degree $s-1$, and a root $c$ of it satisfies $cP_0(c)\ne0$, because $P_0$ has simple non-zero roots.
For any complex number $T$ with $T^s=-c^s/(\upsilon P_0(c))$ the polynomial $z^s+\upsilon T^sP_0(z)$ has the multiple root $c$. So $D(F_T)$, which is a polynomial in $T$ with integer coefficients, has a complex zero;
here conjugation in $\bar g_T$ acts on the coefficients and fixes the indeterminate $T$. The discriminant is nonzero at every positive integer, hence is unbounded on them.
\end{proof}

\section{Quartic forms without real roots: proof of Theorem~\ref{thm:complex}\textup{(a)}}\label{sec:quartic}

In this section $F\in\Z[X,Y]$ is an irreducible quartic form without real roots. Replacing $F$ by $-F$ we may assume that $F$ is positive definite, so that the solutions of \eqref{eq:thue0}
satisfy $F=1$. There is no assumption on $D$, and the notation of Sections~\ref{sec:geometry}--\ref{sec:small-degree} is not used.
For the cases treated by Nagell, see \cite[Th\'eor\`eme~10]{N} and \cite[Th\'eor\`eme~12]{N2}. The proof below applies to all root fields. Let
\[
 \Phi_\epsilon=X^4+\epsilon X^3Y-X^2Y^2-\epsilon XY^3+Y^4,\qquad \epsilon\in\{0,1\}.
\]

\subsection{Four solutions}
Suppose that $F$ has four solutions $P_1,P_2,P_3,P_4$, pairwise non-proportional. Then $F$ is equivalent to a form monic in $X$, so $D$ is the discriminant of an order of a totally complex
quartic field, and by Minkowski's bound
\begin{equation}\label{eq:mink}
 D\ \ge\ \Bigl(\bigl(\tfrac\pi4\bigr)^2\,\frac{4^4}{4!}\Bigr)^2=\frac{4\pi^4}9\ >\ 43 .
\end{equation}
Number the solutions so that $m=|\det(P_1,P_2)|$ is the largest of the six numbers $|\det(P_i,P_j)|$. Then
\[
 mP_3=aP_1+bP_2,\qquad mP_4=cP_1+dP_2,\qquad a,b,c,d\in\Z,\quad 1\le|a|,|b|,|c|,|d|\le m .
\]
Let $k=\max(|ab|,|cd|)$. Since $xy+1\ge x+y$ for integers $x,y\ge1$,
\begin{equation}\label{eq:detm}
 m\ \le\ m\,|\det(P_3,P_4)|=|ad-bc|\ \le\ |ad|+|bc|\ \le\ |abcd|+1\ \le\ k^2+1 .
\end{equation}
The solutions are primitive. Hence, for a prime $p\mid m$, $p$ divides $a$ if and only if it divides $b$; and a prime which divides $a$ and $b$ divides $m$. The same holds for $c,d$.

The form $F(XP_1+YP_2)$ has value $1$ at $(1,0)$ and $(0,1)$. Taking one linear factor from each pair of conjugate factors, and dividing by a number of modulus $1$, we get
\[
 F(XP_1+YP_2)=g\,\bar g,\qquad g=X^2+qXY+uY^2,\qquad q,u\in\C,\ |u|=1 ,
\]
and since $F(mP_3)=F(mP_4)=m^4$,
\begin{equation}\label{eq:gnorm}
 |g(a,b)|=|g(c,d)|=m^2 .
\end{equation}

\begin{lemma}\label{lem:qbound}
\textup{(a)} $|q|\le\Theta_h:=(m^2+1)/h+h$ for every real $h$ with $1\le h\le\min(k,m)$.

\textup{(b)} $D\le\Lambda(m,|q|)$, where $\Lambda(m,x)=16\,(x^2+4)^2(x^2+1)^2\,m^{-12}$.
\end{lemma}
\begin{proof}
\textup{(a)} We may assume $|ab|=k$. By \eqref{eq:gnorm}, $|q|\,k\le m^2+a^2+b^2$. If $k\le m$, then $a^2+b^2\le k^2+1$, so $|q|\le\Theta_k\le\Theta_h$, because $\Theta_h$ decreases for $h\le m$.
If $k>m$, then $|a/b|+|b/a|\le m+1/m$ and $|q|\le m^2/k+m+1/m\le\Theta_m\le\Theta_h$.

\textup{(b)} Dehomogenise at $Y=1$. Let $v=\mathrm{Im}\,q$, $w=\mathrm{Im}\,u$. For a root $\xi$ of $g$, $\bar g(\xi)=\bar g(\xi)-g(\xi)=-2\sqrt{-1}\,(v\xi+w)$, so the resultant of $g$ and $\bar g$ is
$-4\bigl(w^2+v\,\mathrm{Im}(q\bar u)\bigr)$, of absolute value at most $4(1+|q|^2)$. The discriminant of $g\bar g$ is $|q^2-4u|^2$ times the square of this resultant, and it equals $m^{12}D$.
\end{proof}

\subsection{The case \texorpdfstring{$m\ge4$}{m >= 4}}
If $m\ge13$, take $h=\sqrt{m-1}$, which is allowed by \eqref{eq:detm}. Then $\Theta_h^2/m^3=(m+1)^2/(m(m-1))$ decreases with $m$, so $\Lambda(m,\Theta_h)\le\Lambda(13,\Theta_{\sqrt{12}})<41$, against \eqref{eq:mink}.

For fixed $h$, $\Lambda(m,\Theta_h)$ is a sum of powers of $m$ with positive coefficients, hence a convex function of $\log m$. If $4\le m\le9$ and $k\ge3$, take $h=3$: the values at $m=4$ and $m=9$ are less than $35$ and $42$.
If $10\le m\le12$ and $k\ge4$, take $h=4$: the values at $m=10$ and $m=12$ are less than $9$ and $13$. Both contradict \eqref{eq:mink}. By \eqref{eq:detm}, what remains for $m\ge4$ is: $m\in\{4,5\}$ with $k=2$, and
$m=10$ with $k=3$.

Let $m=4$, $k=2$. A pair with product $2$ is excluded by the remark on primes, so $|ab|=|cd|=1$, against \eqref{eq:detm}.

Let $m=k^2+1$ with $k\in\{2,3\}$. Then all the inequalities in \eqref{eq:detm} are equalities: $|\det(P_3,P_4)|=1$, $|ab|=|cd|=k$, one of $|ad|,|bc|$ is $1$ and the other is $k^2$, and $ad$, $bc$ have opposite signs.
After renumbering and changes of sign,
\[
 mP_3=kP_1+P_2,\qquad mP_4=P_1-kP_2,\qquad\text{that is,}\qquad P_1=kP_3+P_4,\quad P_2=P_3-kP_4 .
\]
In the basis $P_3,P_4$ of $\Z^2$ write $\widetilde F(X,Y)=F(XP_3+YP_4)=X^4+e_1X^3Y+e_2X^2Y^2+e_3XY^3+Y^4$. The conditions $\widetilde F(k,1)=\widetilde F(1,-k)=1$ give $e_3=-e_1$, $e_1=kj$ and $e_2=-k^2-(k^2-1)j$ with an integer $j$.
With $z=X-1/X$, which takes all real values, $X^{-2}\widetilde F(X,1)=z^2+e_1z+e_2+2$, and positivity requires
\[
 2-k^2-(k^2-1)\,j-\frac{k^2j^2}4\ >\ 0 .
\]
The roots of the left-hand side are $j=-2$ and $j=-2+4/k^2$, and there is no integer strictly between them for $k=2,3$.

\subsection{The case \texorpdfstring{$m\le3$}{m <= 3}}
\emph{$m=1$.} Then $P_3,P_4$ are $P_1+P_2$ and $P_1-P_2$ up to sign, and $|\det(P_3,P_4)|=2>m$.

\emph{$m=3$.} By the remark on primes, $(|a|,|b|)$ is $(1,1)$, $(1,2)$, $(2,1)$ or $(3,3)$, and likewise $(|c|,|d|)$. If either pair is $(3,3)$, then \eqref{eq:gnorm} gives $|1\pm q+u|=1$, so $|q|\le3$ and
$D\le\Lambda(3,3)<1$. If one of the products $|ab|,|cd|$ is $1$ and the other is $2$, then \eqref{eq:gnorm} gives $|1\pm q+u|=9$, so $|q|\ge7$, and $2|q|\le9+1+4$; so $|q|=7$, $u=1$ and $q$ is real. Then $g$ has real roots, which is
impossible. Both products equal to $1$ contradict \eqref{eq:detm}. If both are $2$, then $3$ divides $ad-bc$, and after renumbering and changes of sign
\[
 3P_3=2P_1+P_2,\qquad 3P_4=P_1+2P_2,\qquad\text{that is,}\qquad P_1=2P_3-P_4,\quad P_2=-P_3+2P_4 ,
\]
and $|\det(P_3,P_4)|=1$. With the notation above for $\widetilde F(X,Y)=F(XP_3+YP_4)$, the conditions $\widetilde F(2,-1)=\widetilde F(-1,2)=1$ give $e_3=e_1=2j$ and $e_2=5j-4$ with an integer $j$. With $z=X+1/X$, which takes all real values with $|z|\ge2$,
$X^{-2}\widetilde F(X,1)=z^2+2jz+5j-6$. At $z=-2$ positivity gives $j>2$, and at $z=-j$ it gives $-(j-2)(j-3)>0$. This is impossible.

\emph{$m=2$.} By the remark on primes, $(|a|,|b|)$ is $(1,1)$ or $(2,2)$. Since $\det(P_1,P_2)$ is even, $P_1\equiv P_2$ modulo $2$, so $P_1\pm P_2$ are not primitive, and $(2,2)$ is excluded. So, up to sign, $2P_3=P_1+P_2$ and
$2P_4=P_1-P_2$; then $|\det(P_3,P_4)|=1$, $P_1=P_3+P_4$ and $P_2=P_3-P_4$. The conditions $\widetilde F(1,1)=\widetilde F(1,-1)=1$ in this basis give $e_2=-1$ and $e_3=-e_1$. With $z=X-1/X$, $X^{-2}\widetilde F(X,1)=z^2+e_1z+1$, so
$e_1\in\{0,\pm1\}$, and the sign of $e_1$ is changed by $X\mapsto-X$. So $F$ is equivalent to $\Phi_0$ or to $\Phi_1$.

\subsection{Conclusion}
We have
\[
 \Phi_\epsilon=\bigl(X^2-Y^2+\tfrac\epsilon2XY\bigr)^2+\bigl(1-\tfrac{\epsilon^2}4\bigr)X^2Y^2 ,
\]
so a solution of $\Phi_\epsilon=1$ has $|XY|\le1$, and the solutions are exactly $(1,0)$, $(0,1)$, $(1,1)$, $(1,-1)$ up to sign. The polynomial $\Phi_0(X,1)$ is the twelfth cyclotomic polynomial, and $\Phi_1(X,1)$ is
irreducible modulo $2$; their discriminants are $144$ and $117$. So $\Phi_0$ and $\Phi_1$ are not equivalent, and $N(\Phi_\epsilon)=4$. By the preceding subsections a form with at least four solutions is equivalent to
$\Phi_0$ or $\Phi_1$, hence has exactly four. This proves Theorem~\ref{thm:complex}\textup{(a)}. \qed

\begin{remark}
As an independent check for $1\le m\le12$, we used exact rational arithmetic, without Lemma~\ref{lem:qbound} or the case distinctions above.
Normalise $P_1=(1,0)$ and $P_2=(a,m)$ with $0\le a<m$ and $\gcd(a,m)=1$.
For each such choice, take unordered pairs $\{P_3,P_4\}$ of primitive vectors $(b,t)$ with $1\le t\le m$ and $1\le|at-mb|\le m$,
requiring also $1\le|\det(P_3,P_4)|\le m$. This gives $2281$ marked configurations in total.

Write $x_i/y_i$ for the three slopes of $P_i=(x_i,y_i)$, $i=2,3,4$, and order them as $r_1<r_2<r_3$.
The monic quartics satisfying $f(x_i/y_i)=y_i^{-4}$ have the form $f_0+A\prod_{j=1}^3(X-r_j)$, with $f_0$ the unique such quartic with zero cubic coefficient.
For an integral quartic we must have $A\in\Z$. Require positivity at $r_1-1$, $r_3+1$, $(r_1+r_2)/2$ and $(r_2+r_3)/2$.
The first two tests bound $A$ on both sides. All four tests and integrality leave $497$ configuration--polynomial pairs, with $13$ distinct polynomials.
By Sturm's theorem exactly three of these have no real root. They occur for $m=2$ and give $\Phi_0(X,1)$ and $\Phi_1(\pm X,1)$ in the basis $P_3,P_4$.
\end{remark}

\section{Complements: small solutions and separated roots}\label{sec:complements}

In this section $F(x,y)=\prod_{j=1}^n(x-\alpha_jy)\in\Z[x,y]$ is irreducible with $F(1,0)=1$, not necessarily minimal, $f(X)=F(X,1)$, and distances are affine. The solutions of \eqref{eq:thue0} are $(1,0)$ and the solutions of
\begin{equation}\label{eq:thue}
 |F(x,y)|=1,\qquad (x,y)\in\Z^2,\quad y\ge1 ,
\end{equation}
up to sign. For a solution of \eqref{eq:thue} put $\theta=x/y$, so that $\prod_j|\theta-\alpha_j|=y^{-n}$; an \emph{affine nearest root} is a root $\alpha$ with $|\theta-\alpha|$ minimal. For a root $\alpha$ and
$\alpha_j\ne\alpha$ write $\varrho_j=|\alpha-\alpha_j|$, and
\[
 \delta_\alpha=\min_j\varrho_j,\qquad Q_\alpha=\prod_{\alpha_j\ne\alpha}\max(1,\varrho_j),\qquad \nu_\alpha=\#\{j:\varrho_j<1\},\qquad \mu_\alpha=n-1-\nu_\alpha .
\]

\begin{lemma}\label{lem:affine}
\textup{(a)} For every root $\alpha$, $Q_\alpha^{\,n-1}\ge2^{-(n-1)(n-2)/2}|D|^{1/2}$.

\textup{(b)} Let $(x,y)$ be a solution of \eqref{eq:thue} with affine nearest root $\alpha$, and $\varepsilon=|\theta-\alpha|$. Then
$|\theta-\alpha_j|\ge\max(\varepsilon,\varrho_j/2)$ for $\alpha_j\ne\alpha$, and
\[
 y^{-n}\ \ge\ 2^{-\mu_\alpha}\,Q_\alpha\,\varepsilon^{1+\nu_\alpha},\qquad y^{-n}\ \ge\ 2^{-(n-1)}\,|f'(\alpha)|\,\varepsilon .
\]

\textup{(c)} Let $(x_1,y_1)$, $(x_2,y_2)$ be distinct solutions of \eqref{eq:thue} with a common affine nearest root $\alpha$ and $y_1\le y_2$. Then
\[
 y_2\ \ge\ \frac12\Bigl(\frac{Q_\alpha}{2^{\mu_\alpha}}\Bigr)^{1/(1+\nu_\alpha)}y_1^{\,\mu_\alpha/(1+\nu_\alpha)}
 \qquad\text{and}\qquad y_2\ \ge\ 2^{-n}\,|f'(\alpha)|\,y_1^{\,n-1}.
\]
\end{lemma}
\begin{proof}
\textup{(a)} For two roots $\alpha_i,\alpha_j$ different from $\alpha$,
$|\alpha_i-\alpha_j|\le\varrho_i+\varrho_j\le2\max(1,\varrho_i)\max(1,\varrho_j)$, and $\varrho_j\le\max(1,\varrho_j)$. In
$|D|^{1/2}=\prod_{i<j}|\alpha_i-\alpha_j|$ there are $(n-1)(n-2)/2$ pairs avoiding $\alpha$, and each
$\max(1,\varrho_j)$ occurs $n-2$ times in these pairs and once in the pair with $\alpha$.

\textup{(b)} $|\theta-\alpha_j|\ge\varepsilon$ by the choice of $\alpha$, and $|\theta-\alpha_j|\ge\varrho_j-\varepsilon$, which is at least $\varrho_j/2$
when $\varepsilon\le\varrho_j/2$. Insert this in $\prod_j|\theta-\alpha_j|=y^{-n}$: for the first inequality use $\varepsilon$ for the $\nu_\alpha$ roots with
$\varrho_j<1$ and $\varrho_j/2$ for the others; for the second use $\varrho_j/2$ for all.

\textup{(c)} By \textup{(b)}, $|\theta_1-\alpha|$ and $|\theta_2-\alpha|$ are bounded from above in terms of $y_1$, and $|\theta_1-\theta_2|\ge1/(y_1y_2)$.
\end{proof}

\begin{proposition}[Small solutions]\label{prop:small}
Assume $|D|\ge2^{(n-1)(3n-4)}$. For each real root and each pair of complex conjugate roots, at most one solution of \eqref{eq:thue} having an affine nearest root among them satisfies
$y<\frac16|D|^{1/(2(n-1)^2)}$. So \eqref{eq:thue} has at most $r+s$ solutions in this range.
\end{proposition}
\begin{proof}
Two solutions with affine nearest roots in the same pair have a common affine nearest root $\alpha$, because $\theta$ is real. The hypothesis and Lemma~\ref{lem:affine}\textup{(a)} give $Q_\alpha\ge2^{n-1}$; in particular $\mu_\alpha\ge1$.
Since $y_1\ge1$ and $1+\nu_\alpha\le n-1$, the first inequality of Lemma~\ref{lem:affine}\textup{(c)} gives
$y_2\ge\frac12(Q_\alpha/2^{n-1})^{1/(n-1)}=\frac14Q_\alpha^{1/(n-1)}\ge\frac14\,2^{-1/2}|D|^{1/(2(n-1)^2)}$.
\end{proof}
\begin{remark}
For the forms $x^n+p\,y\prod_{k=1}^{n-1}(y-kx)$, $p$ a large prime, which are of the type of the first example of \cite[Introduction]{A1}, the $n-1$ solutions $(1,k)$ lie in the range of Proposition~\ref{prop:small} and have distinct affine nearest roots, while $r+s=n$.
\end{remark}

\begin{proposition}\label{prop:affinewindow}
Assume \ABC\ with $b=n(n-1)(n-2)$. For every $\eta>0$ there is $C_4=C_4(n,\eta)$ such that every solution of
\eqref{eq:thue} with affine nearest root $\alpha$ satisfies
\begin{equation}\label{eq:affinewindow}
 \log y\ \le\ \frac{3+3\eta}n\log|D|-\frac1n\log\bigl(\delta_\alpha\,|f'(\alpha)|\bigr)+C_4 .
\end{equation}
\end{proposition}
\begin{proof}
Choose three roots $\alpha_a,\alpha_b,\alpha_c$, let $E=\Q(\alpha_a,\alpha_b,\alpha_c)$, and let $u=u_{abc}(Q)$ for $Q=(x,y)$, as in \eqref{eq:u}. By \ABC\ and Theorem~\ref{thm:cond}\textup{(a)},
$h(u)\le(1+\eta)\frac3n\log|D|+C(b,\eta)$.
On the other hand $h(u)\ge[E:\Q]^{-1}\sum_\sigma\log^+|\sigma u|$, the sum being over the embeddings of $E$ in $\C$. Exactly $[E:\Q]/n$ of them send
$\alpha_b$ to $\alpha$. For such an embedding, with $\sigma\alpha_a=\alpha_k$, $\sigma\alpha_c=\alpha_l$ and $\varepsilon=|\theta-\alpha|$,
\[
 |\sigma u|=\frac{|\alpha-\alpha_l|\,|\theta-\alpha_k|}{|\alpha_l-\alpha_k|\,\varepsilon}
 \ \ge\ \frac{\varrho_l\,\varrho_k/2}{(\varrho_k+\varrho_l)\,\varepsilon}\ \ge\ \frac{\delta_\alpha}{4\varepsilon}\ \ge\ \frac{\delta_\alpha\,|f'(\alpha)|\,y^n}{2^{n+1}},
\]
by Lemma~\ref{lem:affine}\textup{(b)}. Hence $h(u)\ge\log y+\frac1n\log(\delta_\alpha|f'(\alpha)|)-\frac{n+1}n\log2$.
\end{proof}

\begin{theorem}\label{thm:sep}
Let $n\ge5$ and assume \ABC\ for $b=n(n-1)(n-2)$. There is $D_3(n)$ with the following property. Let
$F(x,y)=\prod_{j=1}^n(x-\alpha_jy)\in\Z[x,y]$ be irreducible, with $|\alpha_i-\alpha_j|\ge1$ for all $i\ne j$ and $|D|>D_3(n)$. Then
$N(F)\le2r+1$.
\end{theorem}
\begin{proof}
For every root, $\nu_\alpha=0$, $\delta_\alpha\ge1$ and, by Lemma~\ref{lem:affine}\textup{(a)},
\begin{equation}\label{eq:sepder}
 |f'(\alpha)|=Q_\alpha\ \ge\ 2^{-(n-2)/2}|D|^{1/(2(n-1))} .
\end{equation}
If a non-real root $\alpha$ were an affine nearest root of a solution of \eqref{eq:thue}, then $\varepsilon\ge\frac12|\alpha-\bar\alpha|\ge\frac12$, and
Lemma~\ref{lem:affine}\textup{(b)} would give $1\ge y^{-n}\ge2^{-n}|f'(\alpha)|$, which is false for $|D|$ large. So all affine nearest roots are real.

Let $\alpha$ be a real root and suppose that three distinct solutions of \eqref{eq:thue}, with $y_1\le y_2\le y_3$, have affine nearest root $\alpha$. By Lemma~\ref{lem:affine}\textup{(c)} applied twice,
$y_3\ge2^{-n^2}|f'(\alpha)|^n$. By \eqref{eq:affinewindow} and $\delta_\alpha\ge1$, $\log y_3\le\frac{3+3\eta}n\log|D|-\frac1n\log|f'(\alpha)|+C_4$. Hence
\[
 \Bigl(n+\frac1n\Bigr)\log|f'(\alpha)|\ \le\ \frac{3+3\eta}n\log|D|+C_4+n^2\log2,
\]
and with \eqref{eq:sepder},
\[
 \Bigl(\frac{n^2+1}{2n(n-1)}-\frac{3+3\eta}n\Bigr)\log|D|\ \le\ C_5(n,\eta).
\]
Since $n^2+1>6(n-1)$ for $n\ge5$, the coefficient is positive for $\eta=\frac1{25}$, and the inequality is false for $|D|$ large. So each real root is the affine nearest root of
at most two solutions of \eqref{eq:thue}, and $N(F)\le2r+1$.
\end{proof}

\end{document}